\documentclass[12pt]{amsart}
\usepackage{mathrsfs}
\usepackage{amsfonts}
\usepackage{amssymb, amstext, amscd, amsmath}
\usepackage{amsthm}
\usepackage{times}
\usepackage{tikz}
\usepackage{epstopdf}
\usepackage{txfonts}
\usepackage{xcolor}
\usepackage{indentfirst}
\usepackage[all]{xy}
\usepackage{subfigure}
\usepackage{graphicx}
\usepackage{caption}
\usepackage{placeins}

\theoremstyle{definition}
\newtheorem{thm}{Theorem}[section]
\newtheorem{cor}[thm]{Corollary}

\newtheorem{prop}[thm]{Proposition}
\newtheorem{lem}[thm]{Lemma}

\newtheorem{rem}[thm]{Remark}

\newtheorem{eg}[thm]{Example}

\numberwithin{equation}{section} \numberwithin{equation}{section}
\def\square{\vbox{
		\hrule height 0.4pt
		\hbox{\vrule width 0.4pt height 5.5pt \kern 5.5pt \vrule width 0.4pt}
		\hrule height 0.4pt}}

\let\la=\langle
\let\ra=\rangle

\begin{document}
\title[]{An algorithm to recognize HS presentations}
		
\author{Liyuan Ma$^\S$}
\address{School of Mathematical Sciences, Dalian University of Technology, Dalian 116024, China}
\email{liyuan$\_$ma@126.com}
\thanks{$^\S$Corresponding author}
	
\author{Fengchun Lei$^\dag$}
\address{1. Beijing Institute of Mathematical Sciences and Applications, Beijing 101408, China; 2. School of Mathematical Sciences, Dalian University of Technology, Dalian 116024, China}
\email{leifengchun@bimsa.cn $\&$ fclei@dlut.edu.cn}
\thanks{$^\dag$Supported in part by a grant (No.12331003) of NSFC}

\author{Xuezhi Zhao$^\dag$}
\address{School of Mathematical Sciences, Capital Normal University, Beijing 100048, China}
\email{zhaoxve@mail.cnu.edu.cn}
	
\author{Liang Liang$^*$}
\address{School of Mathematics, Liaoning Normal University, Dalian 116029, China}
\email{liang$\_$liang@aliyun.com}
\thanks{$^*$Supported in part by the Youth Foundation of Liaoning Normal University(No. LS2024Q003), and the Joint Project of Liaoning Provincial Science and Technology Plan (No. 2025-MSLH-431)}

\author{Fengling Li$^{\dag\ddag}$}
\address{School of Mathematical Sciences, Dalian University of Technology, Dalian 116024, China}
\email{fenglingli@dlut.edu.cn}
\thanks{$^\ddag$Supported in part by the Fundamental Research Funds for the Central Universities under Grant No. DUT25LAB302}

\author{Jie Wu}
\address{Beijing Institute of Mathematical Sciences and Applications, Beijing 101408, China}
\email{wujie@bimsa.cn}	
	
%
		
\begin{abstract}
The problem of deciding whether a given finitely presented group is the fundamental group of a compact 3-manifold was shown to be algorithmically unsolvable by Stallings in 1962. However, for several classes of groups (finite, nilpotent, solvable, etc.), positive decidability results are known.

A finite presentation of a group $G$ is called an {\em HS presentation} if it arises from a Heegaard splitting \(H \cup_S U\) of a 3-manifold, where \(H\) is a handlebody and $U$ is a compression body. There exist examples of 3-manifold groups which admit non-HS presentations. In the paper, we prove that there exists an algorithm to decide if a given finite presentation of a group is an HS presentation.


\end{abstract}

\maketitle
\pagestyle{myheadings}	
\markboth{}{}
\section{Introduction}

The fundamental group serves as a bridge between algebra and topology, allowing algebraic methods to be applied to topological and geometric problems. For any finitely presented group \(G = \langle X;  R \rangle\) and any integer \(n \ge 4\), it is known that there exists a closed \(n\)-manifold \(M\) with \(\pi_1(M) \cong G\) (see \cite{CollinsZieschang1993,SeifertThrelfall1980}). In dimension three, however, the situation is far more rigid.

Novikov (\cite{Novikov1955}, 1955) proved that the word problem for finitely presented groups is algorithmically unsolvable. A direct consequence, due to Markov (\cite{Markov1958a,Markov1958b}, 1958), is that for \(k \ge 4\) there is no algorithm to decide whether two \(k\)-manifolds are homeomorphic.

Results of Stallings (\cite{Stallings1962}, 1962) and Waldhausen (\cite{Waldhausen1968}, 1968) suggest that the homeomorphism problem for 3-manifolds can be reduced, to some extent, to the isomorphism problem of their fundamental groups. After Perelman's proof of Thurston's Geometrization Conjecture (refer to \cite{M-T}), it has been known that closed irreducible 3-manifolds are determined by their fundamental groups except for lens spaces $L(p.q)$ whose fundamental groups are finite cyclic groups $\mathbb{Z}_p$ and their classification are explicitly encoded by $(p,q)$.

A group is called a {\em 3-manifold group} if it is isomorphic to the fundamental group of a compact connected 3-manifold. Stallings (\cite{Stallings1962b}, 1962) showed that no algorithm exists to determine if an arbitrary finitely presented group is a 3-manifold group. Nevertheless, some results have been known for several special classes of groups: finite groups (by Milnor \cite{Milnor1957}, 1957), nilpotent groups (by Thomas \cite{Thomas1968}, 1968), solvable groups (by Evans-Moser \cite{EvansMoser1972}, 1972), fibered $3$-manifold groups (by Epstein \cite{Epstein1961}, 1961, and Hempel-Jaco \cite{HempelJaco, HempelJaco1972}, 1972).

Let $H$ be a handlebody of genus $n \ge 1$, $\mathcal{J} = \{J_1,\dots,J_m\}$ a collection of pairwise disjoint simple loops on $\partial H$, and $H_{\mathcal{J}}$ the manifold obtained by attaching 2-handles to $H$ along curves in $\mathcal{J}$ and then capping off any resulting 2-spheres with 3-balls. $H_{\mathcal{J}}$ is called an {\em $m$-relator} 3-manifold. $H_{\mathcal{J}}$ admits a natural Heegaard splitting $H' \cup_S U$ (by push $\partial H$ in $H_{\mathcal{J}}$ slightly into the interior $H_{\mathcal{J}}$), and $\pi_1(H_{\mathcal{J}})$ admits a natural presentation with $n$ generators and $m$ relators as follows:
$$
\langle x_1,\dots,x_n; r_1,\dots,r_m \rangle,
$$
where each \(r_i\) is the conjugacy class in \(\pi_1(H)\) represented by \(J_i\), $1\leq i\leq m$. Such a presentation is called an \emph{\(HS\) presentation} (namely, arising from a Heegaard splitting), and a group which admits such a presentation is called a (3-manifold) \emph{HS group}. Every HS group is a 3-manifold group, but there exist examples of 3-manifold groups which admit non HS presentations (see examples mentioned in Remark \ref{e4.15}). This naturally leads to the following question:

\vskip 2mm\noindent
{\bf Question:} Given a finitely presentation $\langle x_1,\dots,x_n; r_1,\dots,r_m \rangle$ of $G$, can we decide whether it is an HS presentation?

\vskip 2mm
Some progress was made by Null (\cite{Karoline Null}, 2011), who gave a positive answer to the question for groups with two generators and a partial answer in general. The main result of the present paper is that we give an affirmative answer to the Question, see Theorem \ref{t3.10} for the statement of the result.

The paper is organised as follows. In Section~2, we give a brief review on free groups, Whitehead automorphisms, Whitehead algorithm ((Algorithm~1)) and Heegaard splittings. In Section~3, we first present an algorithm (Algorithm~2) to decide if a finite subset of $W(X)$ has a simple geometric realization; then we establish Theorem \ref{t3.10}, which can be regarded as a kind of Whitehead Theorem in geometric version and play an essential role in the proof of Theorem \ref{t3.11}; and finally, some examples are given to show the efficiency of the algorithm.

\section{Preliminaries}\label{preliminaries}

\subsection{Free groups and finitely presented groups}

Let $X=\{x_1,\cdots,x_n\}$ be a set of $n$ letters. A finite sequence
$$x_{i_1}^{\varepsilon_{1}} x_{i_2}^{\varepsilon_{2}} \cdots x_{i_k}^{\varepsilon_{k}}$$
is called a {\em word} with respect to $X$, where $1\leq i_j\leq n$, $\varepsilon_{j}=\pm 1$, $1\leq j\leq k$. We call $k$ the {\em length} of $w$, and denote it by $|w|$. The empty word is denoted by 1, its length is 0. The set which consists of all words with respect to $X$ is denoted by $W(X)$. For $\Omega=\{w_1,\cdots,w_p\}\subset W(X)$, the sum $\sum_{i=1}^p|w_i|$ is called the {\em length} of $\Omega$, and is denoted by $|\Omega|$.

For $u,v\in W(X)$, $uv$ is called the {\em product} of $u$ and $v$. For $1\leq i\leq n$, each of $x_ix_i^{-1}$ and $x_i^{-1}x_i$ is called a {\em cancelling segment}. For $w=uv\in W(X)$, we say that $w'=ux_ix_i^{-1}v$ (or $w'=ux_i^{-1}x_iv$) is the word obtained by {\em inserting} the cancelling segment $x_ix_i^{-1}$ (or $x_i^{-1}x_i$ ) in $w$ between $u$ and $v$, and $uv$ is called the word obtained by {\em deleting} the cancelling segment $x_ix_i^{-1}$ (or $x_i^{-1}x_i$ ) in $w$ between $u$ and $v$. We say that $w_1$ and $w_2$ in $W(X)$ are {\em equivalent}, denote by $w_1\sim w_2$, if $w_2$ is obtained from $w_1$ by a finite operations of deleting and inserting cancelling segments. It is clear that ``$\sim$'' is an equivalent relation in $W(X)$. For $w\in W(X)$, the equivalent class of $w$ is denoted by $\overline{w}$. The set $W(X)/\sim$ of all the equivalent classes is denoted by $F(X)$. The product of words in $W(X)$ naturally induces a {\em product} of the elements in $F(X)$, which makes it to be a group. We call $F(X)$ a {\em free group of rank $n$}, and $X$ a {\em basis} of $F(X)$.

For $u,v\in W(X)$ and $w=uv$, we say that $w'=vu$ is a {\em permutation} of $w$. The subset of $W(X)$ which consists of all the permutations of a word $w\in W(X)$ is usually called a {\em cyclic word} $w$.

A word $w\in W(X)$ is {\em reduced} if no pair of two consecutive letters in $w$ is a cancelling segment, and {\em cyclically reduced} if each word in the cyclic word $w$ is reduced. For a cyclically reduced word $w$, the {\em length} of the cyclic word $w$ is defined to be the length of one of its elements, and still denoted by $|w|$. A subset $\Omega$ of $W(X)$ is {\em reduced} ({\em cyclically reduced}, resp.) if each word in $\Omega$ is reduced (cyclically reduced, resp.).

For $r\in F(X)$, the {\em length} of $r$ is defined to be
$$\min\{|w|: \overline{w} \text{ is in the conjugate class of } r \text{ in } F\},$$
and is denoted by $\|r\|$. $r$ is {\em cyclically reduced} if there is a cyclically reduced word $w\in W(X)$ with $\overline{w}=r$. A subset $R$ of $F(X)$ is {\em cyclically reduced} if each element in $R$ is cyclically reduced.
	
For $R\subset F(X)$, the minimal normal subgroup of $F(X)$ which contains $R$ is called {\em normal closure} of $R$, and denoted by $\la R\ra^N$. Denote the quotient group $F(X)/\la R\ra^N$ by $G$. $\la X;R \ra$ is called a {\em presentation} of $G$, $X$ the {\em generator set} of $G$, and $R$ the {\em relator set} of $G$. When $R$ is a finite subset of $F(X)$, we call $\la X;R \ra$ a {\em finite presentation}. If $G$ admits a finite presentation, $G$ is called a finitely presented group.

\subsection{Whitehead automorphisms and Whitehead algorithm}

Let \( F=F(X)\) be a free group of rank $n$ with a basis $X$. The group of all the automorphisms of $F$ is denoted by Aut($F$) and is called the {\em automorphism group} of $F$.

Let $H$ be an oriented handlebody of genus $n\geq 1$. If  $\mathcal{D}=\{D_1,\cdots,D_n\}$ is a collection of $n$ pairwise disjoint disks properly embedded in $H$ which cuts $H$ into a 3-ball, $\mathcal{D}$ is called a {\em complete system of disks} for $H$. Set $Y_i=\partial D_i$, $1\leq i\leq n$, and $\Delta=\{Y_1,\cdots,Y_n\}$ with induced orientation. We call $\Delta$ a {\em meridian system} of $H$.

Let $\mathcal{X}=\{X_1,\cdots,X_n\}$ be a collection of oriented simple loops on $S=\partial H$ such that $X_i\cap X_j=\emptyset$ and $X_i\cap Y_j=\emptyset$ for $i\neq j$, and $|X_i\cap Y_i|=1$, $1\leq i,j \leq n$. Then the surface obtained by cutting $S$ open along $\mathcal{X}\cup\Delta$ is a disk $D$.

\begin{figure}[!htb]
     \centering
     \includegraphics[scale=0.16]{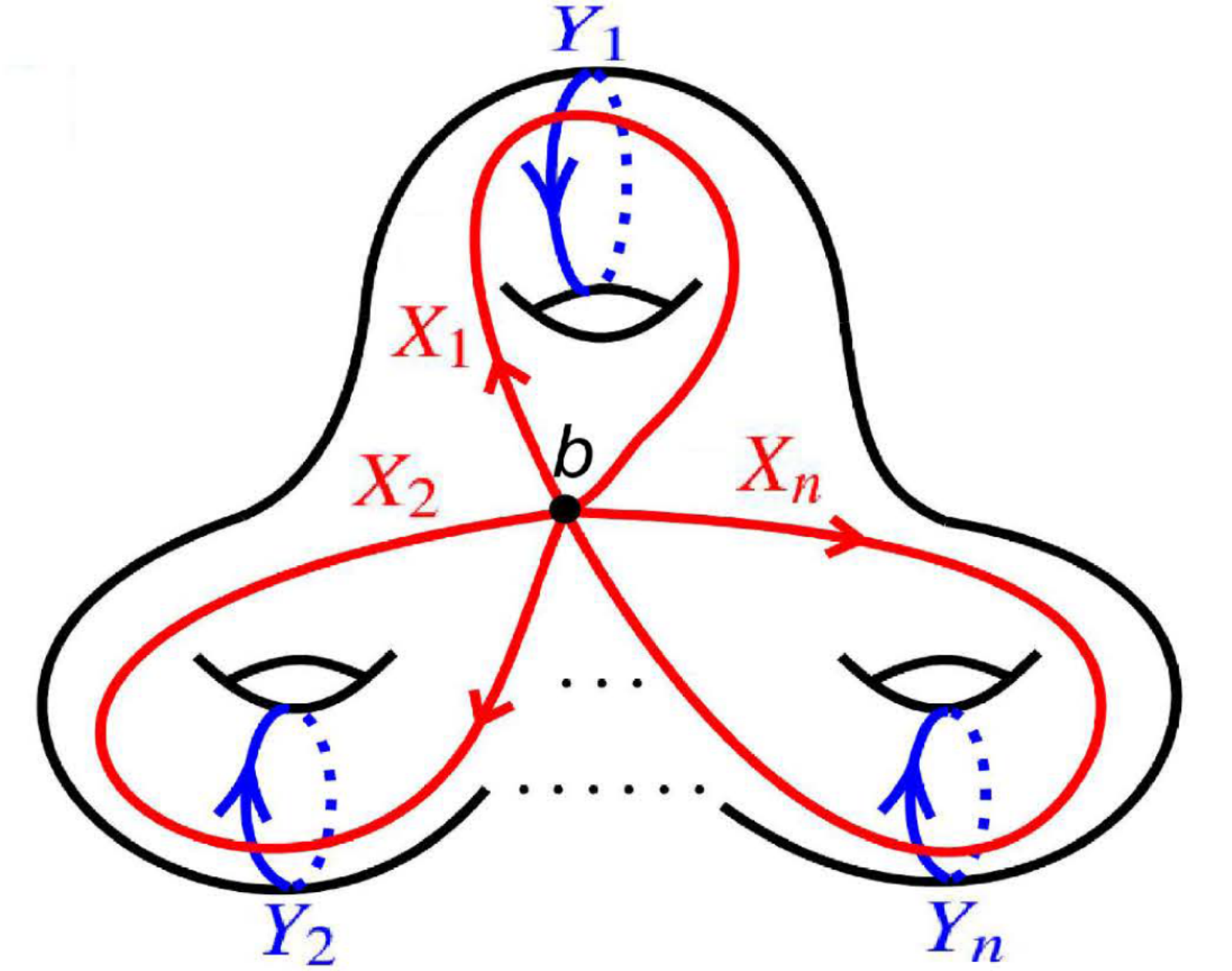}
     \caption[short text]{Canonical basis $X$ dual to $\Delta$}
		\label{basis}
\end{figure}

Choose a base point $b$ in $\text{int}(D)$, and isotope $\mathcal{X}$ on $S$ such that $X_i\cap X_j=b$ for $1\leq i\ne j\leq n$, as shown in Figure \ref{basis}. Then $\pi_1(H,b)$ is a free group $F(X)$ with a basis $X=\{ x_1,\cdots,x_n \}$, where $x_i=[X_i]\in \pi_1(H,b)$, $1\leq i \leq n$. We say that $X$ is a {\em canonical basis} of $\pi_1(H)$ and that $X$ and $\Delta$ are {\em dual} to each other.

Denote by $Q$ the $2n$-punctured 2-sphere obtained by cutting $\partial H$ open along $\Delta$. The two cutting sections of $Y_i$ lying on $\partial Q$ are denoted by $Y_i^+$ and $Y_i^-$ respectively, $1\leq i\leq n$. In the following, we introduce the Whitehead automorphisms of the free group $F(X)$, each of which is determined by an isotopy class of a simple oriented loop on $Q$ in the way as follows. Let $Z$ be a simple loop on $Q$, such that

\vskip 2mm\noindent
($*$) for some $i_0$, $1\leq i_0\leq n$, $Y_{i_0}^+$ and $Y_{i_0}^-$ are lying in different components of $Q-Z$.
See Figure \ref{Z} below.

\begin{figure}[!htb]
     \centering
     \includegraphics[scale=0.15]{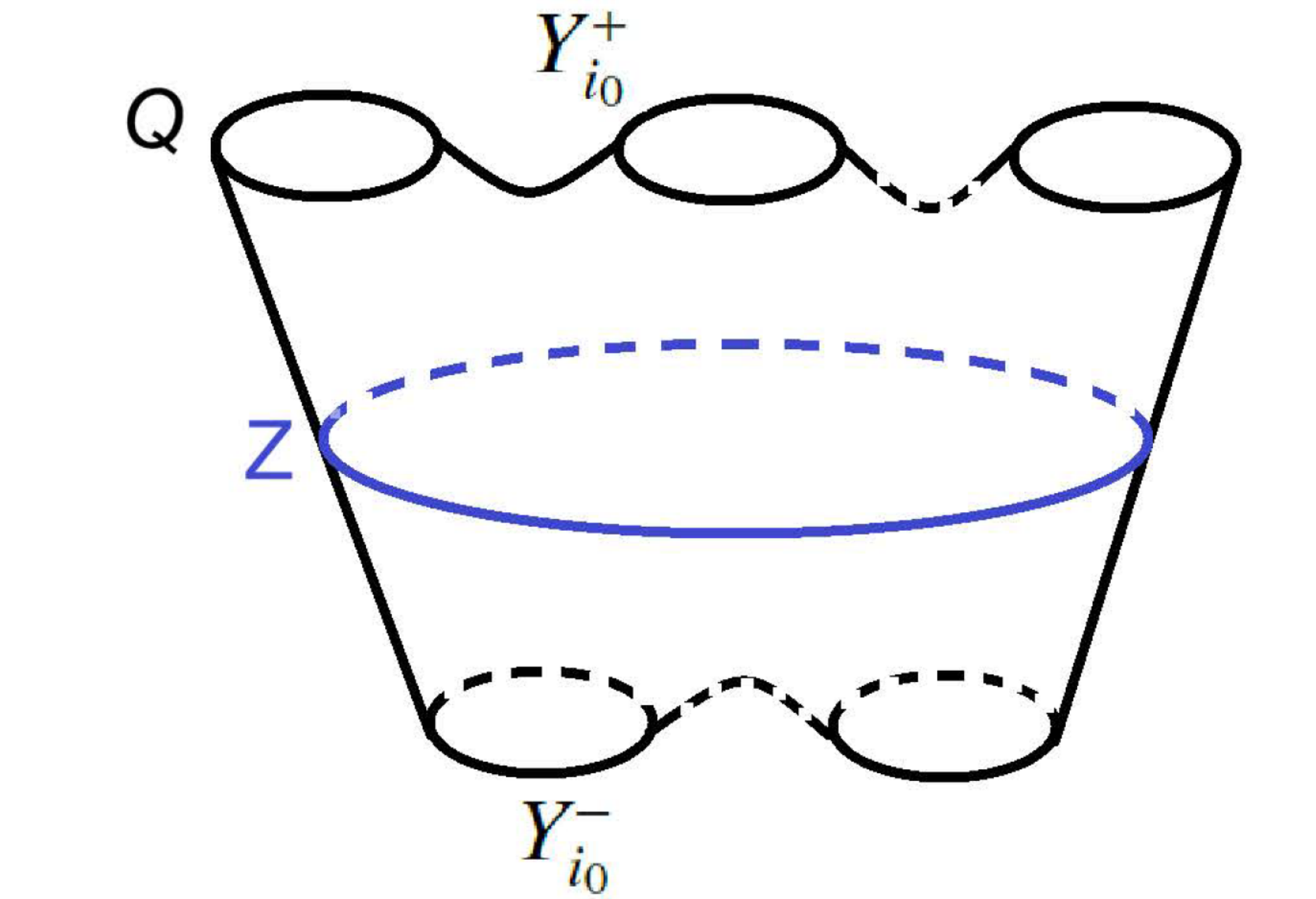}
     \caption[short text]{$Z$ separating $Y_{i_0}^+$ from $Y_{i_0}^-$}
		\label{Z}
\end{figure}

It is clear that $\Delta'=(\Delta - {Y_{i_0}} ) \bigcup \{Z\}$ is also a meridian system of $H$. Then there is a homeomorphism $h: H \rightarrow H$, such that
\begin{equation*}
\begin{aligned}
h(Y_i)  =\begin{cases}
Z, \ \ \ \ \ \ \text{if}\ i=i_0 \\
Y_i, \ \ \ \ \ \text{if}\ i\neq i_0,
\end{cases}
\end{aligned}
\end{equation*}	
$h$ is unique up to Dehn twists along the $\{Y_i\}$ for $i \neq i_0$. If we require $h$ to take a specified basis dual to $\Delta$ to a specified basis dual to $\Delta'$, $h$ is unique up to isotopy. Such $h$ is called a {\em Whitehead homeomorphism}, and the induced automorphism $h_*:\pi_1(H)\to \pi_1(H)$ is called a {\em Whitehead automorphism}.

For a meridian system $\Delta$ of the handlebody $H$ of genus $n\geq 1$, denote by $\mathcal{W}_n$ the set of all the Whitehead automorphisms. For a fixed $n\geq 1$, there are only $2^{n-1}(2^n-1)$ of $Z$ (up to isotopy) subject to above $(*)$, thus $\mathcal{W}_n$ contains $2^{n-1}(2^n-1)$ Whitehead automorphisms.

For $X=\{x_1,\cdots,x_n\}$, set $X^{\pm}=\{x_1,\cdots,x_n,x_1^{-1},\cdots,x_n^{-1}\}$. It follows (refer to \cite{Lau}, \cite{H-L} or \cite{Rap1958}) that all Whitehead automorphisms are divided into two types as follows:

(1) Type I: A $\tau\in \mathcal{W}_n$ of type I if $\tau$ is induced by a permutation on $X^\pm$ such that for any $z\in X^\pm$, $\tau(z^{-1})=\tau(z)^{-1}$;

(2) Type II: Given $a\in X^\pm$, $A\subset X^\pm$ with $a\in A$ and $a^{-1}\notin A$, the pair $(A,a)$ is called Whitehead automorphism of {\em type II} if $(A,a)$ is determined by the actions on each $y\in X^\pm$ as follows:
\begin{equation*}
\begin{aligned}
(A,a)x  =\begin{cases}
xa \ \ \ \ \ \ \ \ \text{if}\ x\in A,\ x^{-1}\notin A,\ x\neq a,a^{-1} \\
a^{-1}x\ \ \ \ \ \text{if}\ x\notin A,\ x^{-1}\in A,\ x\neq a,a^{-1}\\
a^{-1}xa \ \ \ \text{if}\ x,x^{-1}\in A  \\
x\ \  \ \ \ \ \ \ \ \ otherwise.
\end{cases}
\end{aligned}
\end{equation*}	


For $R, R'\subset F(X)$ and $\sigma\in \text{Aut}(F(X))$, if $R'=\sigma(R)$, we say that $R$ and $R'$ are {\em automorphically equivalent}, and denote by $R\approx R'$. For $R=\{r_1,\cdots,r_p\}\subset F(X)$, set $\|R\|=\sum_{i=1}^p\|r_i\|$, and
$$\|R\|_A=\min\{\|R'\|:R'\approx R\},$$
and we call $\|R\|_A$ the {\em automorphic length} of $R$. If $\|R\|=\|R\|_A$, we say that $R$ is of {\em automorphically minimal length} (or {\em automorphically minimal}).

The following theorem is the well-known Whitehead's ``Peak Reduction Lemma'':
	
\begin{thm} \label{t2.1}
Let $R$ and $R'$ be two cyclically reduced finite subsets of $F(X)$.

(1) If $R$ is not automorphically minimal, then there exists a $\tau\in \mathcal{W}_n$ such that $\|\tau(R)\|<\|R\|$.

(2) Assume that both $R$ and $R'$ are automorphically minimal. Then $R\approx R'$ if and only if there exist $\tau_1, \cdots, \tau_s \in \mathcal{W}_n$, such that $\tau_s\circ\tau_{s-1}\circ\cdots\circ\tau_1(R)=R'$, and $\|\tau_i\circ\tau_{i-1}\circ\cdots\circ\tau_1(R)\|=\|R\|$ for $1\leq i\leq s$.
\end{thm}

\begin{rem}
The idea of controlling cancellation between words in a group can be traced from Nielsen's paper (\cite{Nielsen}, 1921), and extended (Theorem \ref{t2.1}) by Whitehead in a topological flavour (\cite{WH}, 1936). Theorem \ref{t2.1} was refined and recast in combinatorial language by Rapaport (\cite{Rap1958}, 1958), Higgins and Lyndon (\cite{H-L}, 1974) and McCool (\cite{McCool}, 1975), also refer to (\cite{CG}, 1977). The third approach to reduction in free groups comes from Stallings (\cite{Stallings1983}, 1983; also refer to \cite{Wade}, 2014) in terms of folding on graphs.
\end{rem}

The following Whitehead Algorithm is well-known (refer to \cite{WH}, \cite{Rap1958} or \cite{Virnig1998} for detail):

\vskip 3mm\noindent	
{\bf Algorithm 1} (Whitehead Algorithm):
\begin{enumerate}
\item Given $a,b\in F(X)$, one can decide if $a\approx b$;
\item Given a finite cyclically reduced subset $R$ of $F(X)$, one can find out the finite list of all the subsets $R'\subset F(X)$ with $R'\approx R$ and $\|R'\|=\|R\|_A$.
\end{enumerate}

\subsection{Heegaard splittings and 3-manifold HS groups}

Let $S=S_n$ be a closed connected orientable surface of genus $n$ ($n\geq 1$), and $\mathcal{J}=\{J_1,\cdots,J_m\}$ a collection of pairwise disjoint simple loops on $S$. The 3-manifold $C$ obtained by attaching 2-handles to $S\times I$ along loops in $\mathcal{J}\times \{0\}$ and filling each resulting 2-sphere with a 3-ball (if any) is called a {\em compression body}. The component $S\times \{1\}$ of $\partial C$ is denoted by $\partial_+ C$, and $\partial C\setminus \partial_+ C$ is denoted by $\partial_- C$. If $\partial_- C=\emptyset$, $C$ is a handlebody of genus $n$.

Let $M$ be a compact connected orientable $3$-manifold, and $S$ a closed orientable surface embedded in $M$. If $S$ splits $M$ into two compression bodies $C_1$ and $C_2$ with $\partial_+ C_1=S=\partial_+ C_2$, we call $S$ a {\em Heegaard surface} for $M$, $C_1\cup_S C$ a {\em Heegaard splitting} of $M$, and $g(S)$ the {\em genus} of the splitting. The minimal number over all genera of Heegaard splittings of $M$ is called the {\em Heegaard genus} of $M$, and is denoted by $g(M)$. It is a well-known fact that any compact connected orientable $3$-manifold admits a Heegaard splitting.

Let $H$ be a handlebody of genus $n\geq 1$, and $H\cup_S C$ a Heegaard splitting for $3$-manifold $M$. $M$ can be obtained by attaching some 2-handles along a collection $\mathcal{J}=\{J_1,\cdots,J_m\}$ of pairwise disjoint simple loops on $\partial H$ and filling each resulting 2-sphere with a 3-ball (if any). Let $X=\{x_1,\cdots,x_n\}$ be a basis of the free group $\pi_1(H)$. Then $\pi_1(M)$ admits a natural presentation as
\begin{equation}
			\langle  x_1,\cdots,x_n; r_1,\cdots,r_m \rangle ,
\end{equation}
where $r_i=[J_i]\in \pi_1(H)$ (after some conjugations) for $1\leq i \leq m$. We call the presentation (2.1) an {\em HS presentation} of $\pi_1(M)$. If a group $G$ admits an $HS$ presentation, we call $G$ an {\em HS group}. It is clear that an HS group is a 3-manifold group.

\begin{rem} \label{e4.15}
(1) Let $M$ be a closed orientable $3$-manifold, and $r(M)$ the rank of $\pi_1(M)$, which is the minimal number of elements needed to generate $\pi_1(M)$. Clearly, $r(M)\leq g(M)$. There exist infinitely many closed orientable $3$-manifolds $M$ with $r(M)<g(M)$. For such a $3$-manifold $M$, let $\la X;R\ra$ be a presentation of $\pi_1(M)$ with $|X|=r(M)$. It is clear that $\la X;R\ra$ is not an HS presentation.

(2) Boileau and Zieschang (\cite{BZ}, 1984) found an example of Seifert fibered space $M$ with $r(M) = 2$ and $g(M) = 3$, Schultens and Weidmann \cite{SW} showed that there are graph manifolds $M$ so that the discrepancy $g(M)-r(M)$ can be arbitrarily large, and Tao Li (\cite{TaoLi}, 2013 ) constructed hyperbolic $3$-manifolds $M$ so that the discrepancy $g(M)-r(M)$ can be arbitrarily large.
\end{rem}

\section{An algorithm to recognize HS presentations}\label{part3}

\subsection{Geometric realizations of words on $\partial H$}

\begin{figure}[!htb]
     \centering
     \includegraphics[scale=0.16]{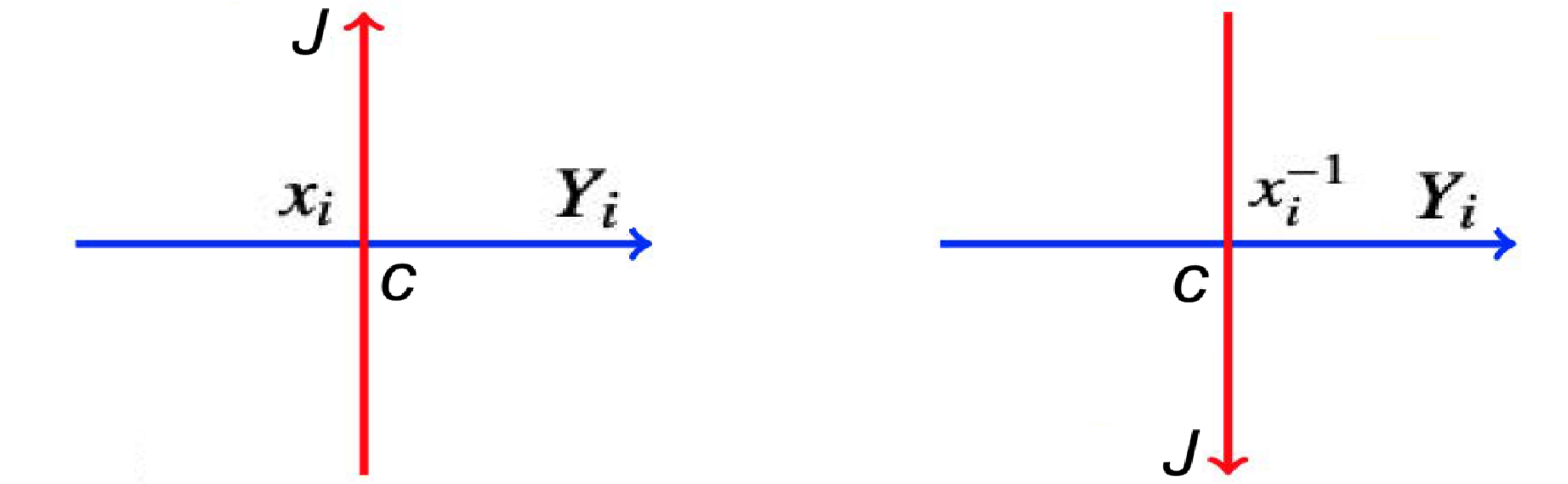}
     \caption[short text]{Positive crossing (left) and negative crossing (right)}
		\label{crossings}
\end{figure}

Use the same notations as in Section 2.2. Let $H$ be an oriented handlebody of genus $n\geq 1$, and $J$ an oriented loop on $\partial H$ based at $b$. We may assume that $J$ is in general position with $\Delta$. Thus, all the self-intersecting points of $J$ are not lying in $\Delta$. For a point $c\in J\cap Y_i$, $c$ is assigned by $x_i$ or $x_i^{-1}$ accordingly, shown as in Figure \ref{crossings}, which is called the {\em sign} of $c$.
	
By going on $J$ along the direction of $J$ from $b$, we write down the signs from left to right we meet sequentially to obtain a word $w\in W(X)$. It is clear that $\overline{w}=[J]\in \pi_1(H)=\la x_1,\cdots,x_n \ra$. If $b\notin J$, by starting from a point in $J$ which is neither a self-intersecting point of $J$ nor a intersecting point of $J$ and curves in $\Delta$, we can similarly obtain a word $w$. It is clear that $\overline{w}$ is conjugate to an element $[K]\in \pi_1(H,b)$, where  $J$ is homotopic to $K$ on $S$. $w$ is called the {\em word} of $J$ with respect to $X$, and denoted by $\omega_\Delta(J)$. Note that different choices of the starting points in $J$ will yield words which differ only by permutations, so we usually regard the word $w$ as a cyclic word. In general, the {\em word set} of a collection $L$ of oriented loops on $\partial H$ can be defined in a similar way, and denoted by $\omega_\Delta(L)$.

On the other hand, given a finite subset $\Omega\subset W(X)$, we can construct a collection $\widehat{L_\Omega}$ of loops on $S=\partial H$ whose word set (with respect to $\Delta$) is $\Omega$, where $X$ is a basis of $\pi_1(H)$ dual to a meridian system $\Delta$ of a handlebody $H$. The construction is as follows.

By cutting $\partial H$ open along $\Delta$ and removing a point $\infty$ in the interior of the resulting surface, we get a $2n$-punctured plane $P$. The two cutting sections of each $Y_i$ are denoted by $Y_i^+$ and $Y_i^-$, $1\leq i\leq n$, see Figure \ref{P} below. For a point $A\in Y_i$, the corresponding paired points in $Y_i^+$ and $Y_i^-$ will be denoted by $A^+$ and $A^-$, respectively.
	
\begin{figure}[h]
\includegraphics[width=.66\textwidth]{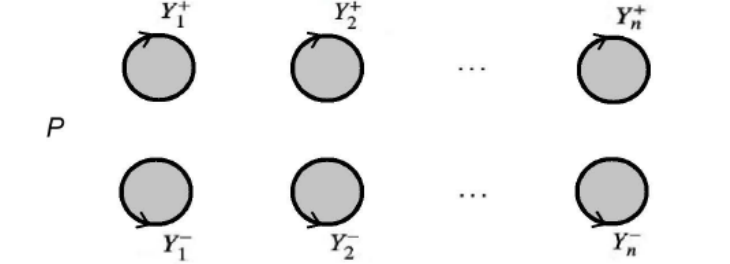}
\caption[short text]{$2n$-punctured plane $P$}\label{P}
\end{figure}
	
Let $X=\{x_1,\cdots,x_n\}$ be a basis dual to $\Delta$, and $w=x_{i_1}^{\varepsilon_{1}} x_{i_2}^{\varepsilon_{2}} \cdots x_{i_k}^{\varepsilon_{k}}\in W(X)$, where $1\leq i_j\leq n$, $\varepsilon_{j}=\pm 1$, $1\leq j\leq k$, we may construct an oriented loop $\alpha$ on $\partial H$ with $[\alpha]=\overline{w}\in \pi_1(H)=F(X)$ as follows: For each $j$, $1\leq j\leq k$, choose a point $A_j\in Y_{i_j}$ so that $A_1,\cdots,A_k$ are distinct points; then for each $j$, $1\leq j\leq k$, take an oriented simple arc $l_j$ properly embedded in $P$ from $A_{i_j}^{\varepsilon_{j}}$ in $Y_{i_{j}}^{\varepsilon_{j}}$ to $A_{j+1}^{-\varepsilon_{j+1}}$ in $Y_{i_{j+1}}^{-\varepsilon_{j+1}}$, where $k+1\equiv 1\mod k$, and $l_k$ passes through the base point $b$. We may require that $L_w=\{l_i:1\leq i\leq k\}$ is in general position. It is clear that for the corresponding oriented loop $\alpha=\widehat{L_w}$ of $L_w$ on $S=\partial H$, $\omega_\Delta(\alpha)=w$. We call $\alpha$ a {\em geometric realization} of $w$. If $\alpha$ is a simple loop on $S$, we call $\alpha$ a {\em simple geometric realization} of $w$. In general, a word may have many different geometric realizations. If $w$ has a simple geometric realization, we say that $w$ is {\em simple}.

From $\Omega=\{w_1,\cdots,w_k\}\subset W(X)$, in a similar way, we can obtain a collection $L_\Omega=\{l_1,\cdots,l_q\}$ of oriented arcs properly embedded in $P$, and the corresponding collection $\widehat{L_\Omega}=\{\alpha_1,\cdots,\alpha_k\}$ of $L_\Omega$ on $S=\partial H$ is a collection of oriented loops on $\partial H$ with $\omega_\Delta(\alpha_i)=w_i$, $1\leq i\leq k$. Note that we require that $\widehat{L_\Omega}$ and $\Delta$ are in general position, all the intersecting points of $\widehat{L_\Omega}$ and $\Delta$, which are corresponding to the letters in $\Omega$, are distinct. We call $\widehat{L_\Omega}$ a {\em geometric realization} of $\Omega$, and if $\widehat{L_\Omega}$ is a collection of pairwise disjoint simple loops on $\partial H$, we call $\widehat{L_\Omega}$ a {\em simple geometric realization} of $\Omega$, or simply, we say that $\widehat{L_\Omega}$ is {\em simple}. If $\Omega$ has a simple geometric realization, we say that $\Omega$ is {\em simple}.
	
In general, a loop in $\widehat{L_\Omega}$ may not be simple, and different loops in $L_\Omega$ may have to intersect.

From $L_\Omega$ on $P$ we can get a graph $\Gamma(\Delta,L_\Omega)$ as follows: Put $\Delta^+\cup\Delta^-\cup L_\Omega$ into $\mathbb{R}^3$ such that by small isotopies around each intersecting points of arcs in $L_\Omega$, so that any two arcs in the resulting arc set $\widetilde{L}_\Omega$ are disjoint. The vertex set of $\Gamma(\Delta,L_\Omega)$ is $V=\{\text{end points of }l\mid l\in \widetilde{L}_\Omega\}$; the edge set $E$ of $\Gamma(\Delta,L_\Omega)$ is defined to be union $E_1\cup E_2$, where
$E_1=\widetilde{L}_\Omega$, and $E_2$ consists of all arcs lying in $\Delta^+\cup \Delta^{-}$ which are bounded by a pair of adjacent vertices in $\Delta^+\cup \Delta^{-}$. $\Gamma(\Delta,L_\Omega)=(V,E)$ is called the {\em word graph} of $\Omega$ with respect to $\Delta$. Each edge $e$ in $E_1$ is called a {\em connecting} edge of $\Gamma(\Delta,L_\Omega)$.

\begin{figure}[!htb]
\centering
\includegraphics[width=.8\textwidth]{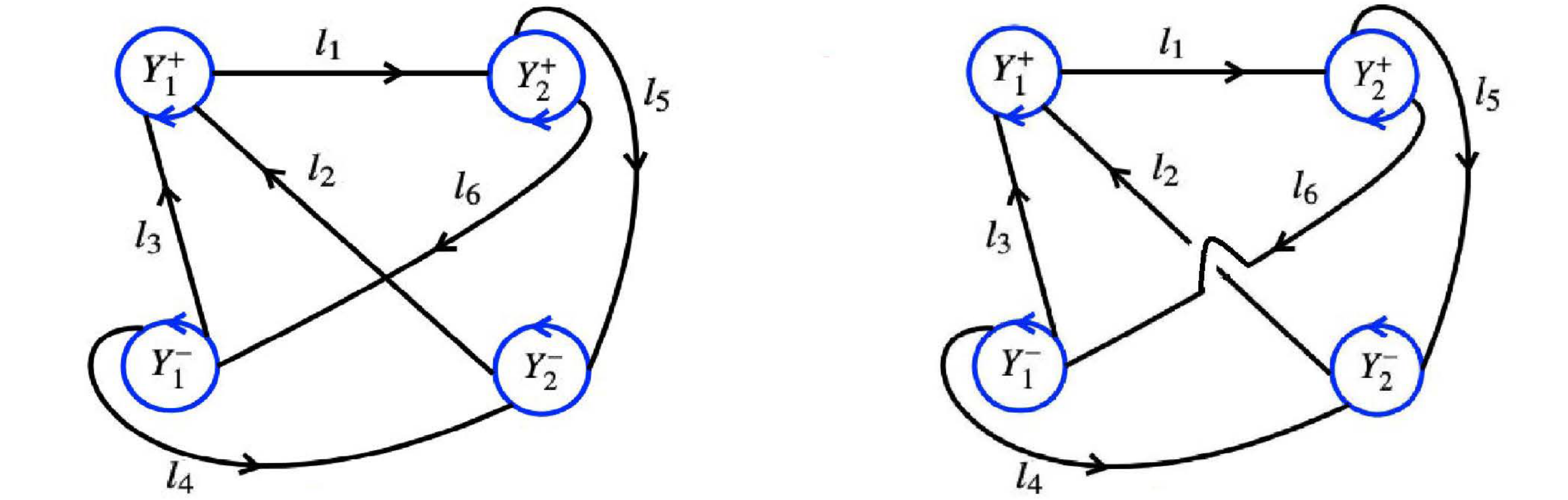}
\caption{Left: a geometric realization of $w$; Right: the word graph of $w$}
\label{GR3}
\end{figure}

\begin{eg} \label{e3.1}
For $w=x_1x_2^{-1}x_1^{-2}x_2^2\in W(\{x_1,x_2\})$, a geometric realization of $w$ is shown in the left of Figure \ref{GR3}, which has a self-intersecting point, the right is the word graph of $w$ with respect to $\Delta$.
\end{eg}	

\subsection{An algorithm to detect simple geometric realizations of words}

\begin{figure}[!htb]
	\centering
	\includegraphics[width=8cm]{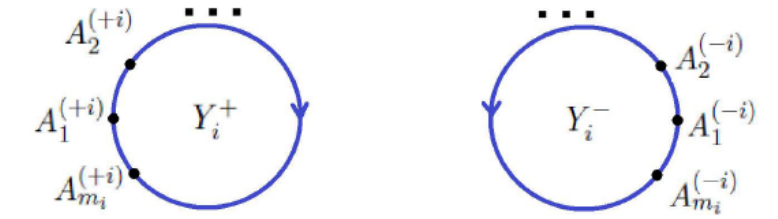}
\caption{$A_1^{(i)},A_2^{(i)},\cdots,A_{m_i}^{(i)}$ on $Y_i^+$ and $Y_i^-$}
\label{f5}
\end{figure}

For $\Omega=\{w_1, w_2, \ldots, w_k\}\subset W(X)$, set $d_j=|w_j|$, $1\leq j\leq k$. Let $\Gamma=\Gamma(\Delta,L_\Omega)$ be the word graph of $\Omega$ with respect to $\Delta$, $\widetilde{L_\Omega}$ the connecting edge subset of $\Gamma$, and $\widehat{L_\Omega}$ a geometric realization of $\Omega$ on $\partial H$. For each $i,\ 1\leq i\leq n$, let $m_i$ to be the total number of times that $x_i^{\pm 1}$ appeared in $\Omega$, and $A_1^{(i)},A_2^{(i)},\cdots,A_{m_i}^{(i)}$ are the ordered points in $\widehat{L_\Omega}\cap Y_i$ along the orientation of $Y_i$. The corresponding points on $Y_i^+$ and $Y_i^-$ are denoted by $A_1^{(+i)},A_2^{(+i)},\cdots,A_{m_i}^{(+i)}$ and $A_1^{(-i)},A_2^{(-i)},\cdots,A_{m_i}^{(-i)}$, respectively, see Figure \ref{f5}.
	
\begin{figure}[!htb]
\centering
\includegraphics[width=11cm]{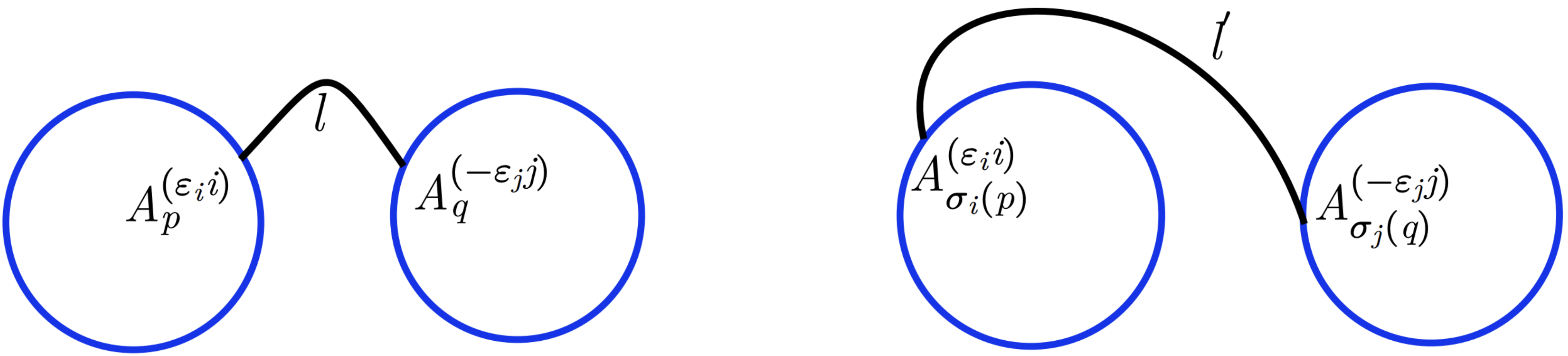}
\caption{Replace $l=(A_p^{(\varepsilon_{i}i)},  A_q^{(-\varepsilon_{j}j)})$ by $l'=(A_{\sigma_i(p)}^{(\varepsilon_{i}i)},  A_{\sigma_j(q)}^{(-\varepsilon_{j}j)})$}
\label{f6}
\end{figure}

Denote by $\Sigma_m$ the symmetric group on $\{1,2,\cdots,m\}$. For each $i$, $1\leq i\leq n$, choose $\sigma_i \in \Sigma_{m_i}$. Now for each connecting edge $l\in \Gamma$, $l=(A_p^{(\varepsilon_{i}i)},  A_q^{(-\varepsilon_{j}j)})$, replace $l$ by an edge $l'=(A_{\sigma_i(p)}^{(\varepsilon_{i}i)},  A_{\sigma_j(q)}^{(-\varepsilon_{j}j)})$ (see Figure \ref{f6}), we obtain a new word graph, which is denoted by $\Gamma_{(\sigma_1,\cdots,\sigma_n)}$. Clearly, $\Gamma_{(\sigma_1,\cdots,\sigma_n)}$ give rise to a geometric realization $L'$ of $\Omega$, and $\Gamma_{(1,\cdots,1)}=\Gamma$.
	
We now construct the surface $S(\Omega; \sigma_{1}, \cdots, \sigma_{n})$ from the word graph $\Gamma_{(\sigma_1,\cdots,\sigma_n)}$ as follows:
	
(1) Embed $\Gamma_{(\sigma_1,\cdots,\sigma_n)}$ into $\mathbb{R}^3$ such that $\Delta^+\cup\Delta^-$ are lying in a plane $P$. For each $i=1,2,\cdots, n$, let $E_i^\varepsilon$ be the disk in $P$ bounded by $Y_i^\varepsilon$, $\varepsilon=\pm 1$, and set
$$\mathcal{E}=\bigcup_{1\leq i\leq n,\varepsilon=\pm 1} E_i^\varepsilon.$$

(2) For each connecting edge $l$ in $\Gamma_{(\sigma_1,\cdots,\sigma_n)}$, say $l=(x_{\sigma_i(p)}^{(\varepsilon_{i}i)},  x_{\sigma_j(q)}^{(-\varepsilon_{j}j)})$, replace $l$ by an band $B=h(I\times I)$, where $h$ is a homeomorphism, such that $h(I\times 0)$ and $h(I\times 1)$ are glued to a small neighbourhood of $x_{\sigma_i(p)}^{(\varepsilon_{i}i)}$ lying in $\partial E_i^{\varepsilon_{i}}$ and a small neighbourhood of $x_{\sigma_j(q)}^{(-\varepsilon_{j}j)}$ lying in $\partial E_j^{-\varepsilon_{j}}$ respectively, all the bands are pairwise disjoint. We further require that the resulting surface $S(\Omega; \sigma_{1}, \cdots, \sigma_{n})$ is orientable. This is always possible.
		
\begin{thm}\label{t3.2}
Let $H$ be a handlebody of genus $n\geq 1$ with a canonical basis $X=\{x_1,\cdots,x_n\}$. Given $\Omega=\{\omega_1, \omega_2, \ldots, \omega_p\}\subset W(X)$. Then $\Omega$ has a simple geometric realization if and only if $S(\Omega; \sigma_{1}, \cdots, \sigma_{n})$ has genus $0$ for some element $\sigma_i$ of symmetric group $\Sigma_{m_i}$, where $m_i$ is the number of $x_i^{\pm}$ appeared in $\Omega$, $1\leq i\leq n$.
\end{thm}

\begin{proof}
Suppose $\Omega$ has a simple geometric realization $\widehat{L_\Omega}=\{\alpha_1,\cdots,\alpha_p\}$, and $m=\sum_{i=1}^{n}m_i$. Then $L_\Omega=\{l_1, l_2, \ldots, l_q\}$ is a collection of pairwise disjoint arcs properly embedded in the $2n$-punctured plane $P$. Assume that $P$ is embedded in a plane $\widehat{P}$, and the disk bounded by $Y_i^+$ ($Y_i^-$, resp.) in $\widehat{P}$ is denoted by $E_i^+$ ($E_i^-$, resp.), $1\leq i \leq n$. Let $N$ be the regular neighborhood of $(\cup_{1\leq i\leq n, \varepsilon=\pm } E_i^\varepsilon)\bigcup(\cup_{j=1}^q l_j)$ in $\widehat{P}$. Then it is clear that $N=S(\Omega; \sigma_{1}, \ldots, \sigma_{n})$ for some $\sigma_i\in \Sigma_{m_i}$, $1\leq i\leq n$, and $g(N)=0$.
	
Now assume that for some $\sigma_i\in \Sigma_{m_i}$, $1\leq i\leq n$, $N=S(\Omega; \sigma_{1}, \ldots, \sigma_{n})$, and $g(N)=0$. Then $N$ can be embedded in a plane $\widehat{P}$. Remove all the interiors of $E_i^\varepsilon$ ($1\leq i\leq n, \varepsilon=\pm$) from $\widehat{P}$ to a $2n$-punctured plane $P$. Then $L_\Omega=\{l_1, l_2, \ldots, l_q\}$ is a collection of pairwise disjoint arcs properly embedded in $P$, and the quotient of $\bigcup_{i=1}^q l_i$ is a simple geometric realization of $\Omega$ on $\partial H$.
	
This completes the proof of the theorem.
\end{proof}

Denote by $\mu$ the number of the components of $S(\Omega; \sigma_{1}, \ldots, \sigma_{n})$. It is clear that $\mu$ is independent of the choice of elements $\sigma_1, \sigma_2, \ldots, \sigma_n$ in corresponding symmetric groups.

By retracting each of the disks $E_i^+$ and $E_i^-$ in $N=S(\Omega; \sigma_{1}, \ldots, \sigma_{n})$ to a vertex and all the bands in $N$ to their cores (as edges), we obtain a graph $\Lambda_\Omega$, which has $2n$ vertices and $q$ edges. When $\Omega$ is cyclically reduced, such a graph is called a {\em Whitehead graph} of $\Omega$. Whitehead graph was first introduced by J. H. C. Whitehead \cite{WH} in 1936 for a finite cyclically reduced subset of $F(X)$.

For a finite graph $\Gamma$ in $\mathbb{R}^3$, the polyhedron $|\Gamma|$ of $\Gamma$ is the union of all vertices and edges in $\Gamma$ (as a subspace of $\mathbb{R}^3$).

\begin{prop} \label{p3.3}
$\chi(S(\Omega; \sigma_{1}, \ldots, \sigma_{n})) = 2n -m$, where $m=\sum_{j=1}^n d_j$ is the sum of lengths of all words in $\Omega$.
\end{prop}

\begin{proof}
It is clear that $N$ is homotopy equivalent to $\Gamma_\Omega$, so $N$ and $|\Gamma_\Omega|$ have the same number of components. By direct counting, we have $\chi(N) = \chi(\Gamma_\Omega) = 2n - m$.
\end{proof}

\begin{prop}\label{p3.4}
Given a finite graph $\Lambda=(\mathcal{V},\mathcal{E})$. Then there exists an algorithm to decide the number of components of $|\Lambda|$.
\end{prop}

\begin{proof}
The algorithm is as follows.

Input: Vertex set $\mathcal{V}$, edge set $\mathcal{E}$.

Output: Number of components of $|\Lambda|$.

Procedure:

\begin{itemize}
  \item For each $e\in \mathcal{E}$, determines the two vertices $V'$ and $V''$ of $e$, and put $V_e=\{V_e',V_e''\}$.
  \item Take $\mathcal{C}$ to be the set $\{V_e\mid e\in E\}$.
  \item For $S',S''\in \mathcal{C}$, if $S'\cap S''\ne\emptyset$, then add $S'\cup S''$ to $\mathcal{C}$, and delete $S'$ and $S''$ from $\mathcal{C}$;
  \item Repeat the operation as above until we get a $\mathcal{C}$ in which no two elements have non-empty intersection;
  \item Count the number of elements in $\mathcal{C}$, which is number of components of $|\Lambda|$.
\end{itemize}
\end{proof}

Let $S_{g,b,c}$ be a compact orientable surface of genus $g$ with $b$ boundary components and $c$ components. Then $\chi(S_{g,b,c})=2c-2g-b$,
it follows $g=c-\frac{1}{2}(\chi(S_{g,b,c})+b)$.

\begin{thm} \label{t3.5}
Let $H$ be a handlebody of genus $n\geq 1$ with a canonical basis $X=\{x_1,\cdots,x_n\}$. Given $\Omega=\{w_1, w_2, \ldots, w_p\}\subset W(X)$. There exists an algorithm to decide if $\Omega$ has a simple geometric realization.
\end{thm}

\begin{proof}
It follows directly from Theorem \ref{t3.2}, Proposition \ref{p3.3} and \ref{p3.4}.
\end{proof}

The algorithm mentioned in Theorem~\ref{t3.5} is called {\em Algorithm 2}.

\begin{rem}
Back to Example \ref{e3.1}, by running Algorithm 2, we can check that the word $w=x_1x_2^{-1}x_1^{-2}x_2^2$ has no simple geometric realization. Note that the Whitehead graph of $w$ is the complete graph $K_4$, which can be embedded into a plane, it follows that the planarity of the Whitehead graph of $w$ cannot guarantee that $w$ has a simple geometric realization. 
\end{rem}

\begin{figure}[!htb]
 \centering
 \includegraphics[width=10cm]{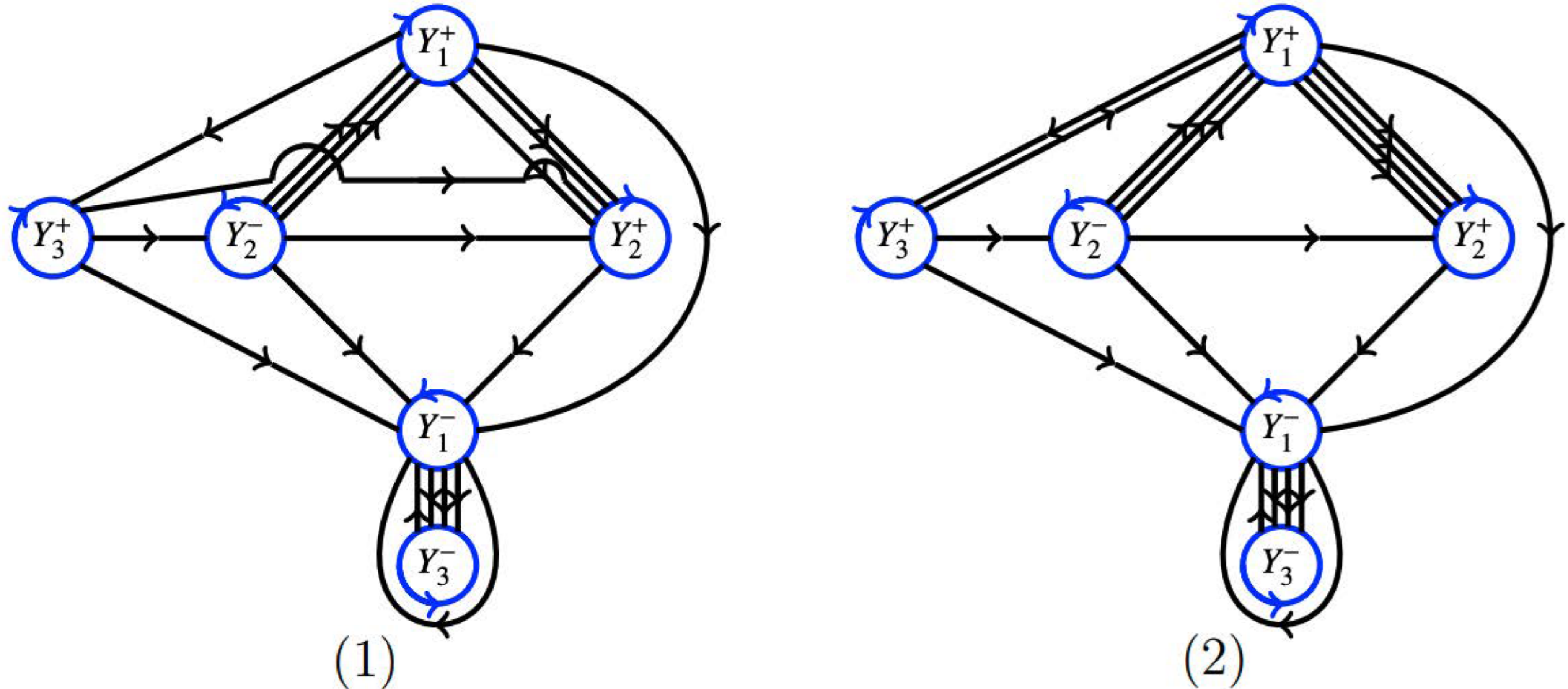}
 \caption{Geometric realizations of $w_1$ and $w_2$} \label{differ}
\end{figure}

\begin{eg} \label{e3.6} The examples here are from
\cite{Karoline Null}. Let $X=\{x_1.x_2,x_3\}$, and  $$
w_1=x_1x_2^{-1}x_1^{-1}x_3x_2^{-1}x_1^{-1}
x_3x_1x_2^{-1}x_1^{-1}x_3x_2x_1x_1x_3^{-1}x_1x_2^{-1} x_2^{-1},
$$
$$
w_2=x_1x_2^{-1}x_1^{-1}x_3 \underline{x_1^{-1}x_1} x_2^{-1}x_1^{-1}x_3x_1x_2^{-1}x_1^{-1}x_3x_2x_1x_1 x_3^{-1}x_1x_2^{-1}x_2^{-1}.$$
Note that $w_1$ can be obtained from $w_2$ by deleting a cancelling segment $x_1^{-1}x_1$ (underlined). It can be checked that $w_1$ has no simple geometric realization on $\partial H_3$, Figure \ref{differ} (1) is a geometric realization of $\omega_1$. However, $w_2$ has a simple geometric realization, shown as in Figure \ref{differ} (2).
\end{eg}

\begin{rem}
In example \ref{e3.6}, $w_1\approx w_2$, so $\overline{w_1}=\overline{w_2}\in F(X)$. Note that $w_1$ is cyclically reduced, which indicates that an equivalent class of a word may contain such two words: the cyclically reduced one does not have a simple geometric realization, while the non cyclically reduced one does. This makes it to be tricky to determine if an conjugacy class of $\pi_1(H)$ contains one word which has a simple geometric realization, because there are infinitely many number of words in the class to be dealt with.
\end{rem}

\subsection{A Whitehead Theorem in geometric version and applications}

Use the notations as before: $H$ is a handlebody of genus $n\geq 1$, $\Delta=\{Y_1,\cdots,Y_n\}$ is a meridian system of $H$, $X=\{x_1,\cdots,x_n\}$ is a canonical basis of $\pi_1(H)$ dual to $\Delta$, $Q$ is the $2n$-punctured 2-sphere obtained by cutting $S=\partial H$ open along $\Delta$, and $Y_i^+$ and $Y_i^-$ are the two cutting sections of $Y_i$ in  $\partial Q$, $1\leq i\leq n$. A simple arc $\gamma$ properly embedded in $Q$ is called a {\em wave} of $Q$ if $\partial\gamma$ is lying in one component of $\partial Q$. $\gamma$ is {trivial} if $\gamma$ cuts out of a disk from $Q$. See Fig \ref{wave} below. All the notations will be used in the proof of the following lemma.

\begin{figure}[!htb]
 \centering
 \includegraphics[width=8cm]{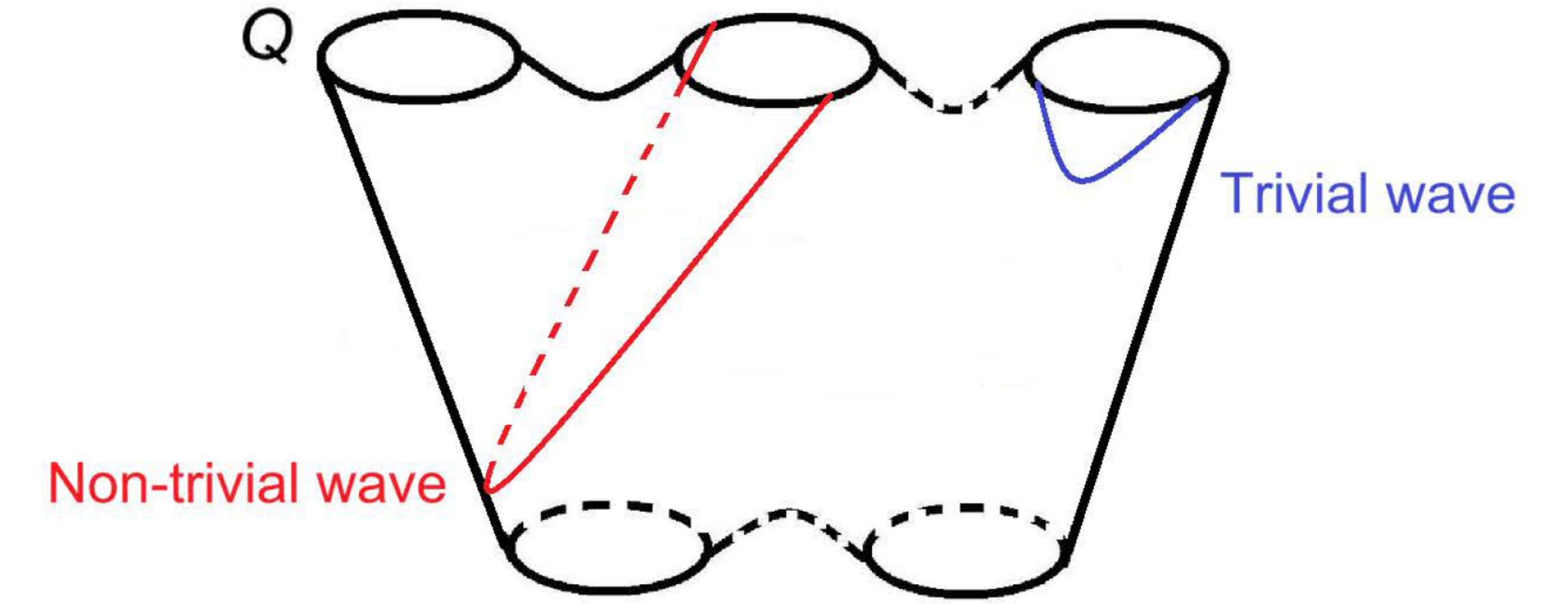}
 \caption{Wave} \label{wave}
\end{figure}

For a finite set $C$, we use $\#(C)$ to denote the number of all the elements in $C$. We compare two pairs $(m_1,n_1)$ and $(m_2,n_2)$ of integers in lexicographical order, that is, $(m_1,n_1)<(m_2,n_2)$ if $m_1<m_2$ or $m_1=m_2$ and $n_1<n_2$.

Note that for a collection $L$ of oriented loops on $\partial H$, the word set $\omega_\Delta$ of $L$ with respect to $\Delta$ can be read from the intersection of $L$ with $\Delta$ dual to $X$. After a Whitehead automorphism $\tau$, the basis is changed to $X'=\tau(X)$, and the word set of $L$ with respect to $\Delta'$ can be read from the intersection of $L$ with $\Delta'$ dual to $X'$.

In the part, we first prove two lemmas which will be used in the proof of the main result of the paper (Theorem \ref{t3.11}).

\begin{lem}\label{L3.8}
Suppose that $\Omega=\{w_1, w_2, \ldots, w_m\}\subset W(X)$ is not cyclically reduced. Then there exist $\tau_1,\cdots,\tau_s\in \mathcal{W}_n$, such that for $\sigma=\tau_s\circ\cdots\circ\tau_1$, $|\sigma(\Omega)|<|\Omega|$, and $\sigma(\Omega)$ is cyclically reduced. Moreover, if $\Omega$ has a simple geometric realization, so does $\sigma(\Omega)$.
\end{lem}
    	
\begin{proof}
Let $L=\{\alpha_1,\cdots,\alpha_m\}$ be a geometric realization of $\Omega$ on $\partial H$, and without no loss of generality, we may assume that $w_1=ux_ix_i^{-1}v$ contains a cancelling segment $x_ix_i^{-1}$ for some $i$, $1\leq i\leq n$. The two intersecting points of $\alpha_1$ and $Y_i$ which are corresponding to $x_i$ and $x_i^{-1}$ in the cancelling segment $x_ix_i^{-1}$ are denoted by $P_1$ and $P_2$, respectively. $P_1$ and $P_2$ bound a wave $\beta$ with $\text{int}(\beta)\cap\Delta=\emptyset$. $\beta$ is a simple arc properly embedded in $Q$, say, $\partial\beta\subset Y_i^+$. We may assume that $\beta$ is a non-trivial wave, thus $\beta$ cuts $Q$ into two planar surfaces $Q_1$ and $Q_2$ with $\#(\partial Q_1),\#(\partial Q_2)\geq 2$, and one of them, say $Q_1$, has $Y_i^-$ as a boundary component. $\{P_1,P_2\}$ cuts $Y_i$ into two simple arcs $\gamma_1$ and $\gamma_2$, say $\gamma_1$ is lying in a boundary component of $Q_1$, see Figure \ref{GR}(1).

Set $Z=\beta\cup \gamma_1$ and push $Z$ slightly into the interior of $Q$ by isotopy. Then $Z$ is a simple loop on $Q$ such that $Y_i^+$ and $Y_i^-$ are lying in different components of the surface obtained by cutting $Q$ open along $Z$, see Figure \ref{GR}(2). Set $\Delta'=(\Delta-\{Y_i\})\cup\{Z\}$.

\begin{figure}[!ht]
\centering
\includegraphics[scale=.22]{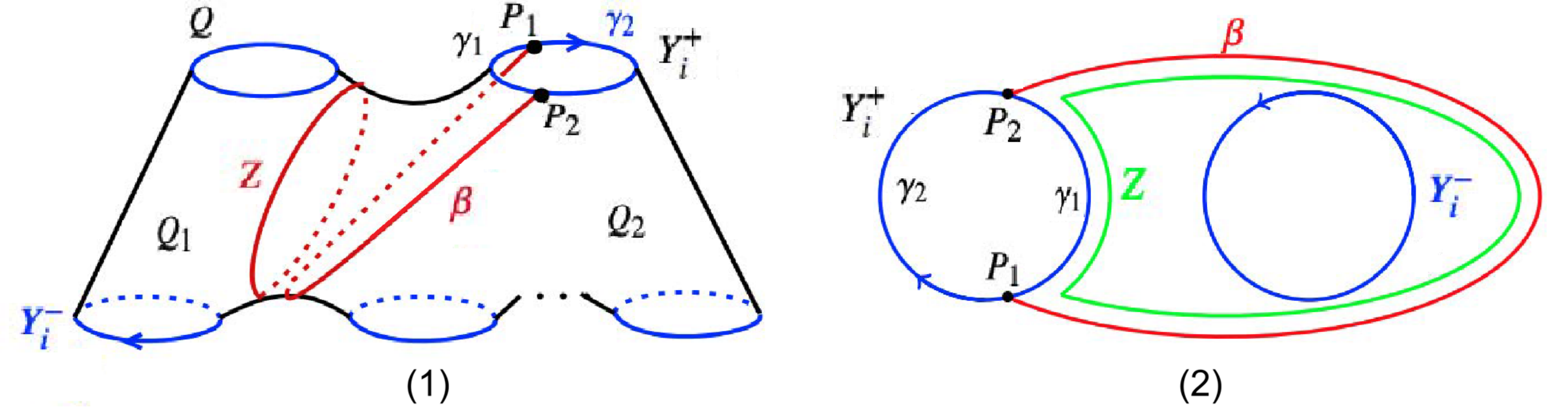}
\caption[short text]{$\beta$ and $Z$}
\label{GR}
\end{figure}

We can use $Z$ to get a Whitehead homeomorphism $h: H\to H$ such that $h(\Delta)=\Delta'$ with $h(Y_i)=Z$ and $h(Y_j)=Y_j$ for all $j \neq i$, $1\leq j\leq n$. $h$ induces a Whitehead automorphism $\tau=h_*: \pi_1(H)\to \pi_1(H)$.

Obviously, for all $j\neq i$, $1\leq j\leq n$, and all $k$, $1\leq k\leq m$,
$$\alpha_k\cap h(Y_j)=\alpha_k\cap Y_j, $$
so $\#(\alpha_k\cap h(Y_j))=\#(\alpha_k\cap Y_j)$.

Now compare $\#(\alpha_k\cap Z)$ with $\#(\alpha_k\cap Y_i)$, $1\leq k\leq p$. Assume $\alpha_k\cap Y_i$ has $t_k$ points in the interior of $\gamma_2$, then
$$\#(\alpha_1\cap Z)=\#(\alpha_1\cap Y_i)-2-t_1<\#(\alpha_1\cap Y_i),$$
and
$$\#(\alpha_k\cap Z)=\#(\alpha_k\cap Y_i)-t_k\leq \#(\alpha_k\cap Y_i), \text{ for } 2\leq k\leq p.$$
Therefore, $|\Omega|=|\omega_\Delta(L)|\geq |\omega_{\Delta'}(L)|+2$.

If $\alpha_1$ has a cyclic cancelling pair (i.e., $\alpha_1=x_iux_i^{-1}$ or $\alpha_1=x_i^{-1}ux_i$ for some $i$), the proof can be done in the same way as above.

The proof of the first conclusion is finished by an induction on $|\Omega|$.

If $L$ is a simple geometric realization of $\Omega$, it is clear that $L$ is also a simple geometric realization of $\sigma(\Omega)$.
\end{proof}

\begin{lem}\label{L3.9}
Let $H$ be a handlebody of genus $n\geq 1$, and  $L$ a collection of $m$ pairwise disjoint simple oriented loops on $\partial H$ with a canonical basis $X$ dual to $\Delta$, and $\Omega=\omega_{\Delta}(L)=\{w_1, w_2, \ldots, w_m\}\subset W(X)$ cyclically reduced with $|\Omega|>\|\overline{\Omega}\|_A$. Then there exists a $\tau\in \mathcal{W}_n$ (induced by a Whitehead automorphism $h$), such that for $\Delta'=h(\Delta)$, $\Omega'=\omega_{\Delta'}(L)$ is cyclically reduced, and $|\Omega'|<|\Omega|$ (i.e., $\|\overline{\Omega'}\|<\|\overline{\Omega}\|$).
\end{lem}
    	
\begin{proof}
By the assumption, $\|\overline{\Omega}\|$ ($=|\Omega|$) is not automorphically minimal. By Theorem \ref{t2.1}(1), there exists a $\tau\in \mathcal{W}_n$, (induced by a Whitehead automorphism $h$), such that for $\mathcal{D}'=h(\mathcal{D})$ with dual basis $X'$, $\Delta'=\partial\mathcal{D}'$, $\Omega'=\omega_{\Delta'}(L)$ with $\|\overline{\Omega'}\|<\|\overline{\Omega}\|=|\Omega|$. Set $\delta=\|\overline{\Omega'}\|-\|\overline{\Omega}\|= \|\overline{\Omega'}\|-|\Omega|$. It is clear that $ \|\overline{\Omega}\|_A-\|\overline{\Omega}\|\leq\delta <0$. We may assume that $\tau$ is chosen subject to that

\vskip 2mm\noindent
($**$): $(\delta, |\Omega'|)$ is minimal among all Whitehead automorphisms in $\mathcal{W}_n$.

\vskip 2mm
As before, denote by $Q$ the $2n$-punctured 2-sphere obtained by cutting $S=\partial H$ open along $\mathcal{Y}$. The two cutting sections of $Y_i$ lying on $\partial Q$ are denoted by $Y_i^+$ and $Y_i^-$ respectively, $1\leq i\leq n$. Set $L_Q=L\cap Q$. $L_Q$ is a collection of pairwise disjoint arcs properly embedded in $Q$. Since $\Omega$ is cyclically reduced, for each $l\in L_Q$, $l$ is not a wave, that is, the two end points of $l$ are lying in distinct components of $\partial Q$.

Let $Z$ be the simple loop in the interior of $Q$ by which $\tau$ is determined. The complete system of disk curves dual to $\tau(X)$ is  $\Delta'=(\Delta-\{Y_{k}\})\bigcup\{Z\}$, for some $k$, $1\leq k\leq n$. $Y_{k}^+$ and $Y_{k}^-$ are lying in different components of the surface obtained by cutting $Q$ open along $Z$, say, $Q^+$ with $Y_{k}^+\subset \partial Q^+$ and $Q^-$ with $Y_{k}^-\subset \partial Q^-$. Thus, $Q=Q^+\cup_Z Q^-$, see Fig \ref{F10}(1). Set $\widehat{L_Q}=\cup_{l\in L_Q}l$. We may further assume that $L_Q$ and $Z$ are in general position and $\widehat{L_Q}\cap Z$ has the minimal number of points up to isotopy of $Q$.

\begin{figure}[!htb]
 \centering
 \includegraphics[width=10cm]{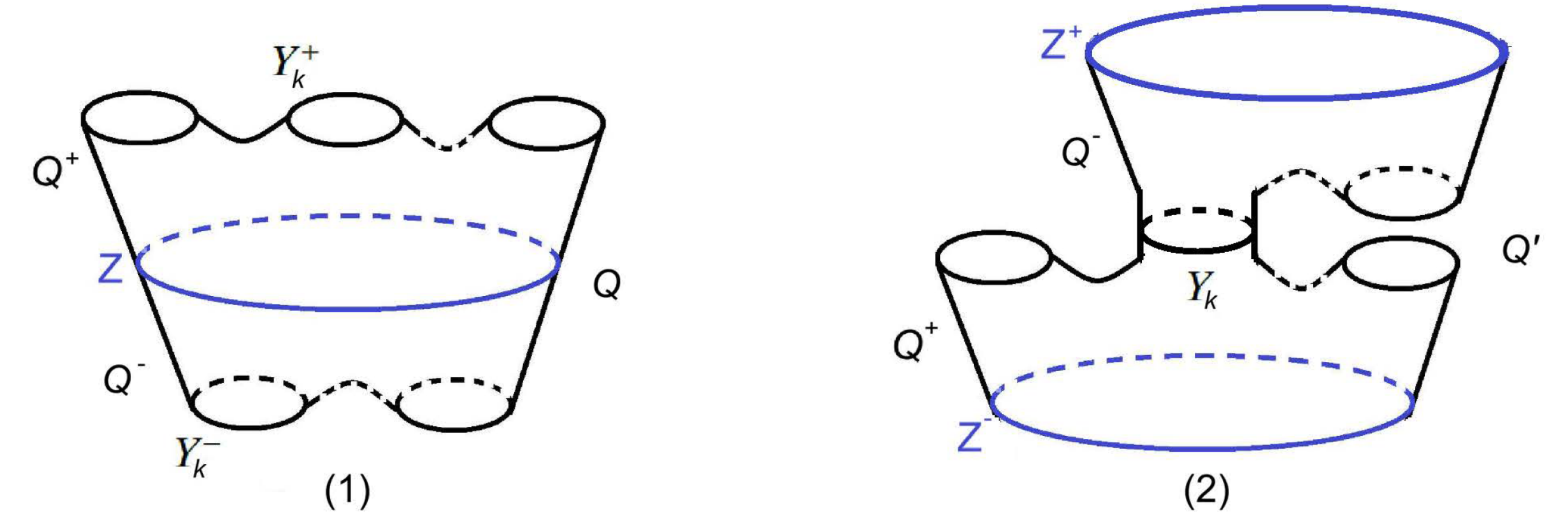}
 \caption{$Q$ and $Q'$} \label{F10}
\end{figure}

Similarly, denote by $Q'$ the $2n$-punctured 2-sphere obtained by cutting $S=\partial H$ open along $\mathcal{Y}'$. $\partial Q'=\{Y_i^+,Y_i^-\mid 1\leq i\leq n, i\neq k\}\cup\{Z_+,Z_-\}$, where $Z_+$ and $Z_-$ are the two cutting sections of $Z$. $Q'=Q^+\cup_{Y_k} Q^-$, see Fig \ref{F10}(2). Set $L_{Q'}=L\cap Q'$. $L_{Q'}$ is a collection of pairwise disjoint arcs properly embedded in $Q'$.

If $\Omega'=\omega_{\Delta'}(L)$ is cyclically reduced, the proof is done. In the following, we assume that $\Omega'$ is not cyclically reduced. Thus, there exists at least one wave in $L_{Q'}$. We may further assume that no wave in $L_{Q'}$ is trivial.

{\bf Assertion 1.} For each wave $l\in L_{Q'}$, $\partial l\subset Z^+$ or $Z^-$, and $l\cap Y_k=\emptyset$.

If fact, if $\partial l\subset Y_j^+$ or $Y_j^-$, $j\neq k$, then $l$ is disjoint from $Z$, $l$ would be a wave in $L_Q$ for $Q$, a contradiction to the assumption that $L_Q$ has no wave. Thus, $\partial l\subset Z^+$ or $Z^-$. If $l\cap Y_k\neq\emptyset$, note that $Y_k$ is separating in $Q'$, $l$ would have a sub-arc which is a wave in $L_Q$ for $Q$, again a contradiction.

For a wave $l$ in $L_{Q'}$, say $l\subset Q^+$, $\partial l=\{p_1,p_2\}\subset Z^+$, $\partial l$ cuts $Z$ into two simple arcs $\gamma_1$ and $\gamma_2$ with $\gamma_1\cup \gamma_2=Z$ and $\gamma_1\cap \gamma_2=\partial l$. $l$ cuts $Q^+$ into two surfaces $Q^+_1$ and $Q^+_2$ with $Q^+_i\cap Q^-=\gamma_i$, $i=1,2$. Say $Y^+_k\subset Q^+_2$, set $E=Q^+_1\cup_{\gamma_1}Q^-$. We may choose such a wave $l$ that no wave $l'$ in $L_{Q'}$ is contained in $Q^+_1$ (so in $E$) with $\partial l'\subset \gamma_1$. We now regard $Q$ as punctured disk in a plane so that $Y_k^+$ is the outermost boundary component of $Q$, see Fig \ref{ff} below.

\begin{figure}[!htb]
 \centering
 \includegraphics[width=8cm]{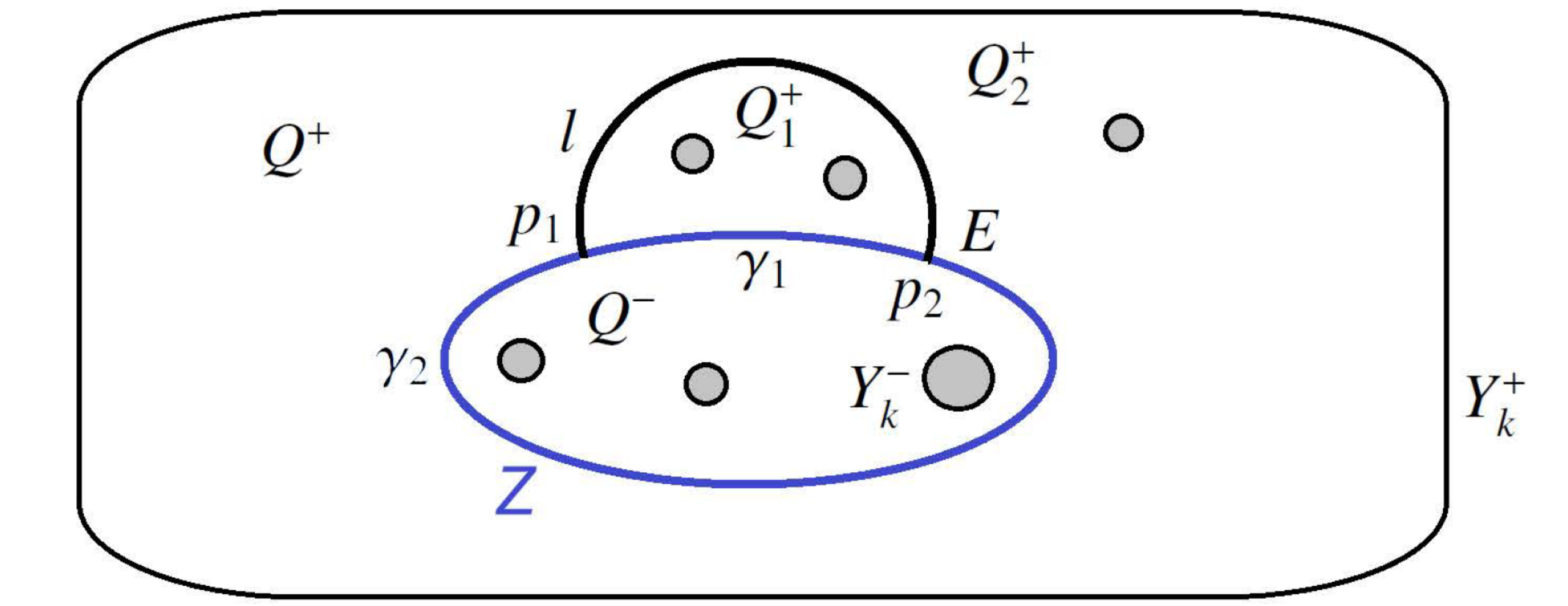}
 \caption{$E=Q^+_1\cup_{\gamma_1}Q^-$ in $Q$} \label{ff}
\end{figure}

Set $A=L\cap Z$, $A_i=L\cap \text{int}(\gamma_i)$, $i=1,2$, $B=L\cap Y_k$, and $\omega$ the set of all waves in $L_{Q'}$ for $Q'$. Then $A=A_1\cup A_2\cup\{p_1,p_2\}$, and it follows from Assertion 1 that $\delta=\|\Omega'\|-|\Omega|=\#(A)-\#(B)-2\#(\omega)$.

{\bf Assertion 2.} There is no wave $l'$ in $\omega$ so that $l'$ is lying in $E$, and one end of $l'$ is lying in the interior of $\gamma_1$ and the other end of $l'$ is lying in the interior of $\gamma_2$.

Otherwise, let $N=f(I\times I)$ be a small regular neighbourhood of $l$ in $Q$ with $l=f(I\times \frac{1}{2})$ and $f((\partial I)\times I)\subset Z$, and $N'=f'(I\times I)$ be a small regular neighbourhood of $l'$ in $Q$ with $l'=f'(I\times \frac{1}{2})$ and $f'((\partial I)\times I)\subset Z$, and set $E'=\overline{(E-N')\cup N}$. Denote by $Z^*$ the outermost boundary component of $E'$, see Fig \ref{ff1} below. It is clear that $Y^+_k$ and $Y^-_k$ are lying in the distinct components of the surface obtained by cutting open $Q$ along $Z^*$, so $Z^*$ determines a $\tau^*\in \mathcal{W}_n$ (induced by a Whitehead automorphism $h^*$), such that for $\mathcal{D}^*=h^*(\mathcal{D})$ with dual basis $X^*$, $\Delta^*=\partial\mathcal{D}^*$, and $\Omega^*=\omega_{\Delta^*}(L)$ is obtained from $\Omega'$ by deleting the two cyclic cancelling segments yielded by the waves $l$ and $l'$. Thus, $|\Omega^*|=|\Omega'|-4$ and $\|\overline{\Omega^*}\|=\|\overline{\Omega'}\|$, which contradicts to the minimality of $(\delta, |\Omega'|)$.

\begin{figure}[!htb]
 \centering
 \includegraphics[width=8cm]{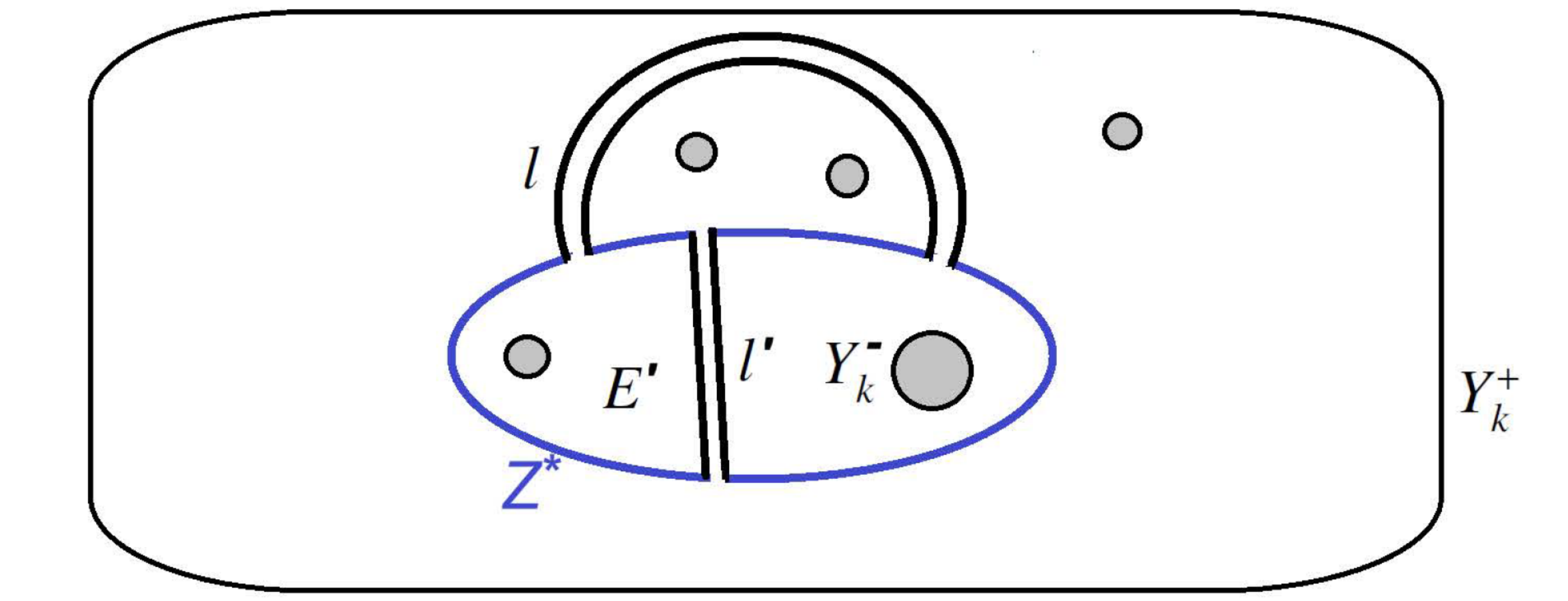}
 \caption{$E'$ and $Z^*$} \label{ff1}
\end{figure}

By Assertion 2, for each wave $l'\in \omega-\{l\}$, either $\partial l'\subset \text{int}(\gamma_1)$ with $l'\subset Q^-$, or $\partial l'\subset \text{int}(\gamma_2)$ with $l'\subset Q^+$, or $\partial l'\subset \text{int}(\gamma_2)$ with $l'\subset Q^-$. Set $Z''=\overline{(Z-\gamma_1)\cup l}$ and isotope $Z''$ outward slightly, see Figure \ref{14} below. It is clear that $Y^+_k$ and $Y^-_k$ are lying in the distinct components of the surface obtained by cutting open $Q$ along $Z''$, so $Z''$ determines a $\tau''\in \mathcal{W}_n$ (induced by a Whitehead automorphism $h''$), such that for $\mathcal{D}''=h''(\mathcal{D})$ with dual basis $X''$, $\Delta''=\partial\mathcal{D}''$, and $\Omega''=\omega_{\Delta''}(L)$ is obtained from $\Omega'$ by deleting the cyclic cancelling segments yielded by the waves $l$ and all $l'\in \omega-\{l\}$ with $\partial l'\subset \text{int}(\gamma_1)$ and $l'\subset Q^-$, along the other points of $L\cap \gamma_1$ (if any). Thus, $|\Omega''|\leq |\Omega|-2$ and $\|\overline{\Omega''}\|\leq\|\overline{\Omega}\|$, which again contradicts to the minimality of $(\delta, |\Omega'|)$.

\begin{figure}[!htb]
 \centering
 \includegraphics[width=8cm]{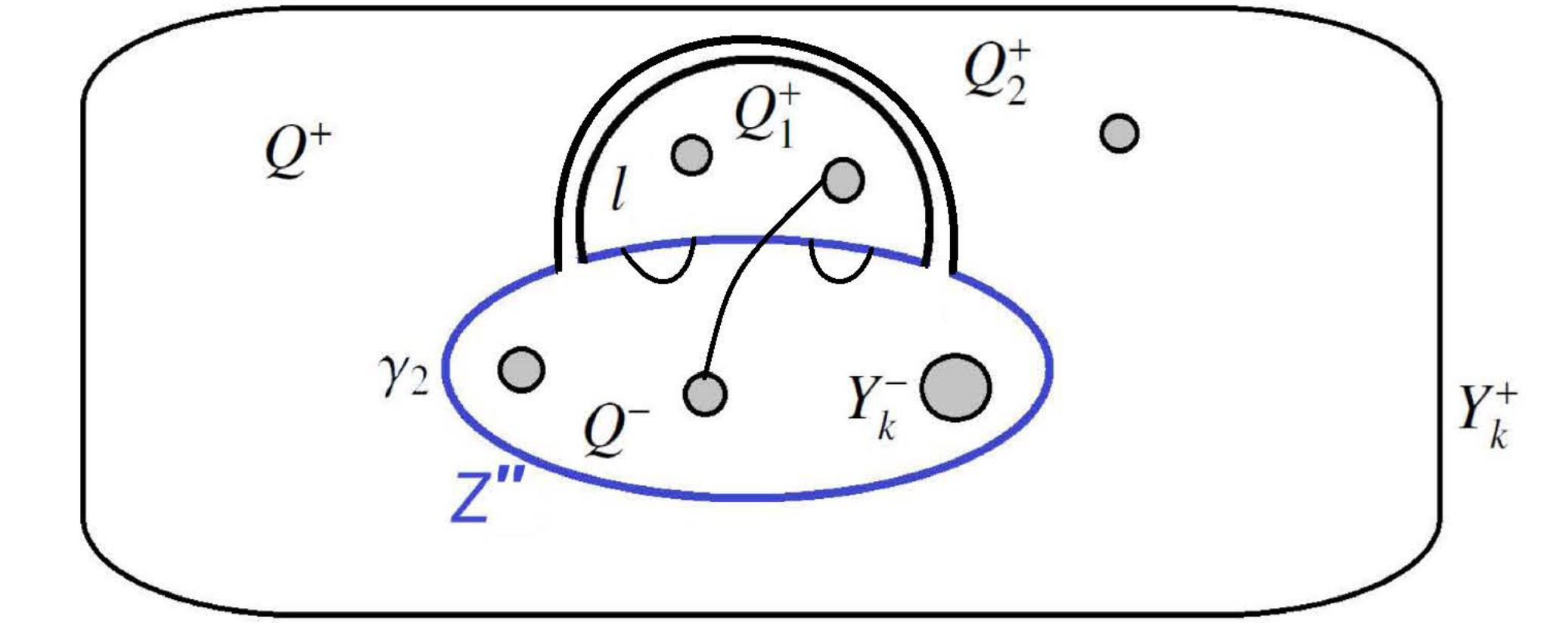}
 \caption{$E^*$ and $Z^*$} \label{14}
\end{figure}

This completes the proof.
\end{proof}

The following theorem can be regarded as a Whitehead Theorem in geometric version.

\begin{thm}\label{t3.10}
Let $H$ be a handlebody of genus $n\geq 1$ with a canonical basis $X$, and $\Omega_0=\{w_1, w_2, \ldots, w_m\}$ a cyclically reduced subset of $W(X)$ with $|\Omega_0|>\|\overline{\Omega_0}\|_A$. Suppose that $\Omega_0$ has a simple geometric realization $L$. Then there exist $\tau_1,\cdots,\tau_s\in \mathcal{W}_n$, for $\sigma_i=\tau_i\circ\cdots\circ\tau_1$, $\Omega_i=\sigma_i(\Omega_{i-1})$ is cyclically reduced and has a simple geometric realization, $|\Omega_i|<|\Omega_{i-1}|$, $1\leq i\leq s$, and $|\sigma_s(\Omega_0)|=\|\Omega_0\|_A$ (hence, $R_0=\overline{\sigma_s(\Omega_0)}$ is automorphically minimal and simple). Moreover, each automorphically minimal subset $R$ of $F(X)$ with $R\approx R_0$ is simple.
\end{thm}

\begin{proof}
Since $|\Omega_0|>\|\overline{\Omega_0}\|_A$, by Lemma \ref{L3.9}, there exists a $\tau_1\in \mathcal{W}_n$ such that $\tau_1(\Omega_0)$ is cyclically reduced, $|\tau_1(\Omega_0)|<|\Omega_0|$, and $L$ is a simple geometric realization of $\tau_1(\Omega_0)$. If $|\tau_1(\Omega_0)|>\|\Omega_0\|_A$, repeat the same operation as before. A finite induction on $|\Omega_0|-\|\overline{\Omega_0}\|_A$ will complete the proof of the first conclusion of the theorem.

Let $R$ be an automorphically minimal subset of $F(X)$ with $R\approx R_0$. By Theorem \ref{t2.1}(2), there exist $\rho_1, \cdots, \rho_t \in \mathcal{W}_n$, for $\psi_j=\rho_j\circ\rho_{j-1}\circ\cdots\circ\rho_1$, such that  $R_j=\psi_j(R_{0})=\rho_j(R_{j-1})$, $1\leq j\leq t$,  $\psi_t(R_0)=R$, and $\|\psi_j(R_0)\|=\|R_0\|=\|\overline{\Omega_0}\|_A$, $1\leq j\leq t$. Set $\Phi_0=\sigma_s(\Omega_0)=\omega_\Delta(L)$. Denote by $Z_1$ the simple loop in the interior of $Q$ by which $\rho_1$ is determined, where $Q$ the surface obtained by cutting $\partial H$ open along $\Delta$,  $Y^+_k$ and $Y^-_k$ are lying in the distinct components of the surface obtained by cutting $Q$ open along $Z_1$, $\Delta_1=(\Delta-\{Y_k\})\cup \{Z_1\}$, and $\Phi_1=\omega_{\Delta_1}(L)$. We may further require that $Z_1$ satisfies that 

\vskip 2mm\noindent
($***$): $Z_1$ and $L$ are in general position and $|\Phi_1|$ is minimal among all simple loops $Z_1'\subset \text{int}(Q)$ with $\rho_1'(R_0)=\rho_1(R_0)$, where $\rho_1'$ is the Whitehead automorphism determined by $Z_1'$. 

\vskip 2mm
By a similar argument to the proof of Lemma \ref{L3.9}, we can show that $\Phi_1$ has no two waves $l$ and $l'$ such that $\partial l$ and $\partial l'$ are separating each other, and even no waves. It follows that $\Phi_1$ is cyclically reduced. Thus, $|\Phi_1|=\|\Phi_1\|=\|\Phi_0\|=|\Phi_0|=\|\Omega_0\|_A$.

We may re-choose $\rho_2, \cdots, \rho_t \in \mathcal{W}_n$ as well in a similar way. This completes the proof of the second conclusion of the theorem.
\end{proof}

We are now in a position to prove the main result of the paper.

\begin{thm}\label{t3.11}
Let $G=\la  x_1,\cdots,x_n; r_1, \cdots, r_m \ra $ be a finitely presented group, where $R = \{r_1, r_2, \cdots, r_m\}$ is cyclically reduced. There exists an algorithm to determine whether it is an HS presentation.
\end{thm}

\begin{proof}
Here is the algorithm:

{\bf Step 1}: By running Algorithm 1 to find an automorphically minimal subset $\Omega$ of $W(X)$ with $|\Omega|=\|\overline{\Omega}\|=\|R\|_A$;
  	
{\bf Step 2}: Construct the surface $S(\Omega;\sigma_1,\dots,\sigma_n)$, for $\sigma_i\in \Sigma_{m_i}$, $1\leq i\leq n$;
 	
{\bf Step 3}:
By running Algorithm 2 to check if $g(S(\Omega; \sigma_{1}, \cdots, \sigma_{n}))=0$ for some $(\sigma_1,\cdots,\sigma_n)\in S_{m_1}\times\cdots\times S_{m_n}$. If YES, a simple geometric realization $\widehat{L_{\Omega}}$ can be obtained from $S(\Omega; \sigma_{1}, \cdots, \sigma_{n})$, and $\la X;\Omega \ra$ (therefore $\la X;R \ra$) is an HS presentation; if NO, $\la X;\Omega \ra$ is not a HS presentation.
\end{proof}

\begin{cor}\label{c3.12}
Let $G=\la x_1,\cdots,x_n; r_1,\cdots,r_m \ra$ be an H presentation of $3$-manifold group $G$, where $R = \{r_1, r_2, \cdots, r_m\}$ is cyclically reduced. There exists an algorithm to determine if there exists a proper subset $R'$ of $R$ such that $G=\la x_1,\cdots,x_n; R' \ra$.
\end{cor}

\begin{proof}
Let $L=\{\alpha_1,\cdots,\alpha_m\}$ be a simple geometric realization of $R_1=R$. Here is the algorithm: Cut $S=\partial H$ open along $L$ to get surface $S_1$, and the two cutting sections of $\alpha_i$ are denoted by $\alpha_i^+$ and $\alpha_i^-$, $1\leq i\leq m$. Check if $S_1$ has a component $P_1$ such that some $\alpha_i^+$ (or  $\alpha_i^-$) is lying in $\partial P_1$, and $\alpha_i^-$ (or  $\alpha_i^+$) is not lying in $\partial P_1$. If NO, the algorithm terminates. If YES, remove $r_i$ from $R_1$ to get $R_2$. Repeat the same operation on $R_2$. After a finite number of such operations, the algorithm terminates with an output $R'$.

It is clear that $\la x_1,\cdots,x_n; R' \ra$ is a presentation of $G$.
\end{proof}

The following are some examples.

\begin{eg}
Let $G=\la x_1,x_2;w\ra$, where
$w=x_1x_2^{-1}x_1^{-2}x_2^2x_1^{-2}x_2^2$. By running Algorithm 1 on $w$, we find $|w|=\|w\|_A=10$. By running Algorithm 2 on $w$, we find that $w$ is not simple, so $G$ is not an HS presentation.
\end{eg}

\begin{eg}\cite{Karoline Null}
Let $X=\{x_1,x_2,x_3\}$, and
$$
w_1=x_1x_2^{-1}x_1^{-1}x_3x_2^{-1}x_1^{-1}
x_3x_1x_2^{-1}x_1^{-1}x_3x_2x_1x_1x_3^{-1}x_1x_2^{-1} x_2^{-1},
$$
$$
w_2=x_1x_2^{-1}x_1^{-1}x_3 \underline{x_1^{-1}x_1} x_2^{-1}x_1^{-1}x_3x_1x_2^{-1}x_1^{-1}x_3x_2x_1x_1 x_3^{-1}x_1x_2^{-1}x_2^{-1}$$
be the two words in Example \ref{e3.6}, which differ from a cancelling pair $x_1^{-1}x_1$ (underlined).
By running Algorithm 1 on $\omega_1$, we obtain a $\tau\in \text{Aut}(F_3)$ so that $\tau(X)=\{z,y,x_3\}$ and $w'=\tau(w_1)= z^{-1}x_3x_3z^{-1}x_3y^{-1}z^{-1}z^{-1}x_3^{-1}yyy$ with $|w'|=\|w_1\|_A=12$. By running Algorithm 2 on $w'$, we find that $w'$ has a simple geometric realization, shown as in Figure~\ref{GR1}. Thus, $G=\la X; w_1\ra$ is an HS presentation, therefore $G$ is a 3-manifold group.

\begin{figure}[!htb]
 \centering
    	\includegraphics[scale=0.24]{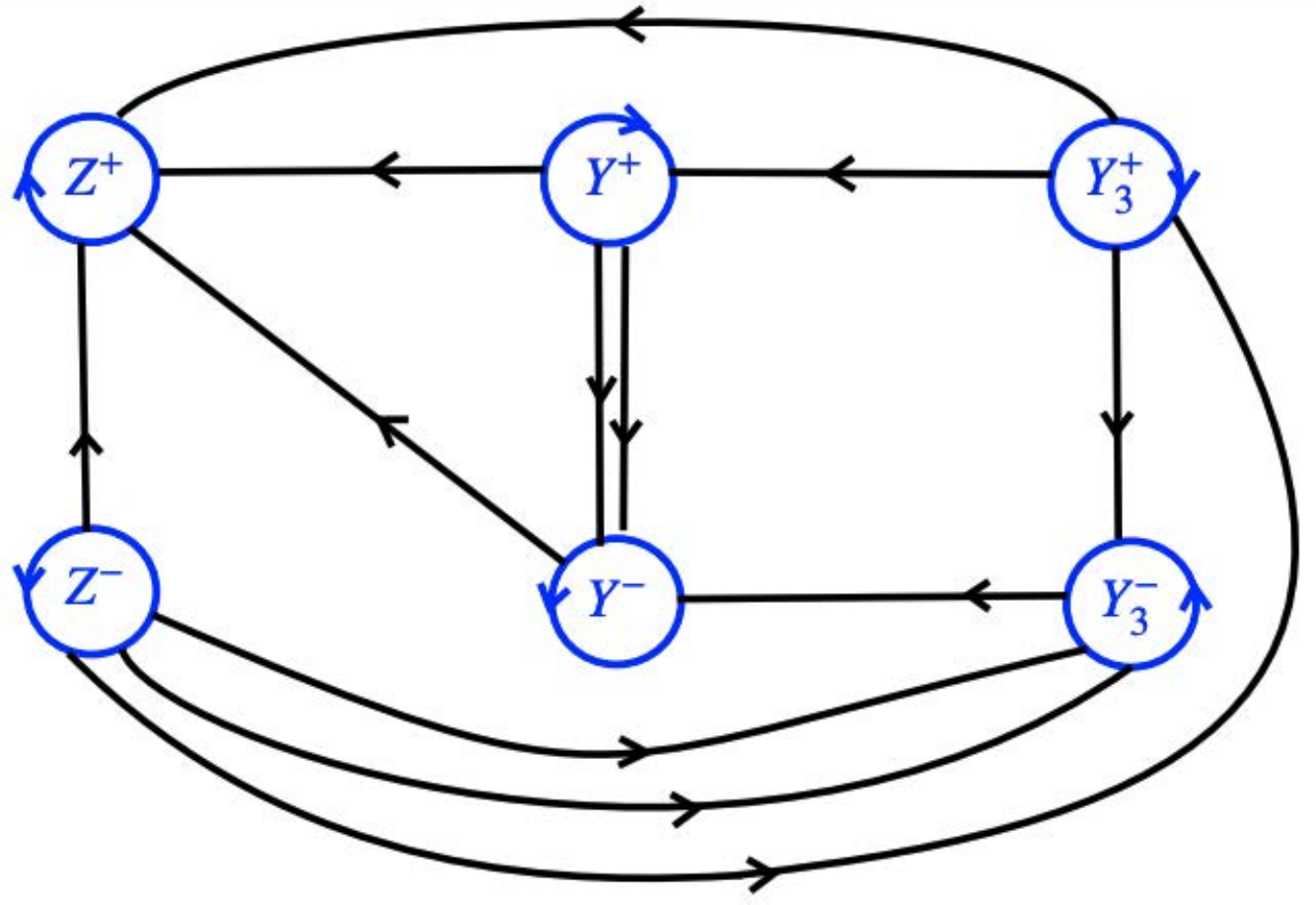}
    	\caption{A simple geometric realization of $w'$} \label{GR1}
    \end{figure}
\end{eg}

\begin{eg}
(1) Let $G = \la x_1, x_2|x_1^2x_2x_1x_2x_1^4, x_1x_2^3x_1x_2\ra $, denote the two relators by $\omega_1$ and $\omega_2$ respectively, and $\Omega=\{w_1,w_2\}$ with  $|\Omega| = 15$. By running Algorithm 2 and 1 on $\Omega$ to get $\Omega' = \{x_1x_2^2x_1^4, x_2x_1^{-1}x_2x_1^{-1}x_2^2\}$ with $|\Omega'|=\|\Omega\|_A=13$, and $\Omega'$ has a simple geometric realization, as shown in Figure \ref{GR2}. Thus, $G$ is a $3$-manifold group.

\begin{figure}[!htb]
    	\centering
    	\includegraphics[scale=0.26]{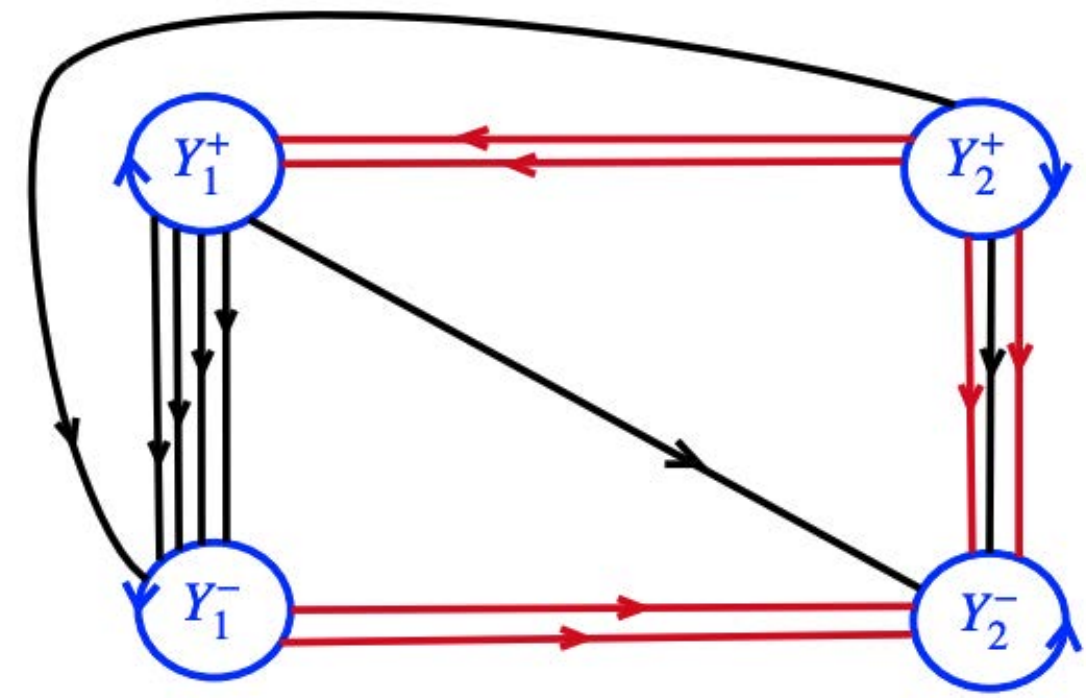}
    	\caption{A simple geometric realization of $w'$}
    \label{GR2}
\end{figure}


(2) Let $G = \la x_1, x_2, x_3|x_1x_2x_1x_2, x_1x_3x_1x_3, x_2^3x_3^3\ra$, denote the three relators in $G$ by $\omega_1$,  $\omega_2$ and $\omega_3$ respectively, and $\Omega=\{\omega_1,\omega_2,\omega_3\}$ with $|\Omega| = 14$. By running Algorithm 1 and 2 on $\Omega$ to get $\Omega' = \{y_1^{-2}, y_2^{-4}y_1y_3, y_3^2\}$ with $|\Omega'|=\|\Omega\|_A=10$, and $\Omega'$ has a simple geometric realization, as shown in Figure \ref{3r}. Thus, $G$ is a $3$-manifold group.

\begin{figure}[!ht]
     \centering
      \includegraphics[scale=0.25]{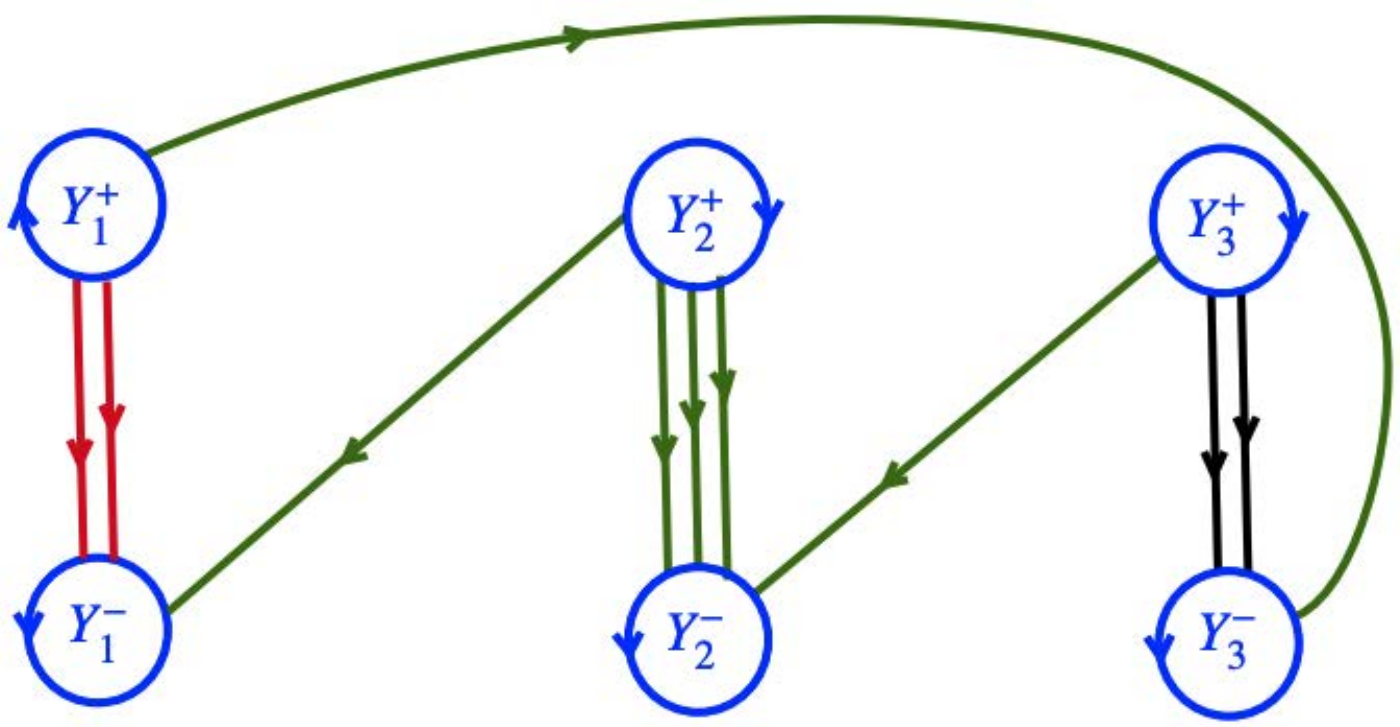}
      \caption[short text]{A simple geometric realization of $\Omega'$}
	  \label{3r}
\end{figure}
\end{eg}

\section*{Tool Use}

No generative AI tools were used in the
preparation of this manuscript.

\FloatBarrier
\bibliographystyle{amsplain}

\end{document}